\documentclass[12pt,a4paper]{amsart}

\usepackage[T1]{fontenc}
\usepackage{lmodern}
\usepackage[utf8]{inputenc}
\usepackage[english]{babel}
\usepackage[hmargin=1.1in,vmargin=1.09in]{geometry}
\usepackage{microtype}
\usepackage{mathrsfs}
\usepackage{amssymb,mathtools}
\usepackage[hidelinks]{hyperref}
\hypersetup{pdftitle={Weyl law for the p-width of k-cycles}}

\numberwithin{equation}{section}
\theoremstyle{plain}
\newtheorem{theorem}{Theorem}[section]
\newtheorem{proposition}[theorem]{Proposition}
\newtheorem{lemma}[theorem]{Lemma}

\theoremstyle{definition}
\newtheorem{definition}[theorem]{Definition}
\theoremstyle{remark}

\AddToHook{env/theorem/begin}{\samepage}
\AddToHook{env/proposition/begin}{\samepage}
\AddToHook{env/lemma/begin}{\samepage}
\AddToHook{env/definition/begin}{\samepage}

\DeclareMathOperator{\spt}{spt}
\DeclareMathOperator{\Vol}{Vol}
\DeclareMathOperator{\dist}{dist}
\DeclareMathOperator{\Id}{Id}
\DeclareMathOperator{\tr}{tr}
\newcommand{\F}{\mathcal F}
\newcommand{\M}{\mathcal{M}}
\newcommand{\Mass}{\mathbf{M}}
\newcommand{\R}{\mathcal R}
\newcommand{\I}{\mathcal I}
\newcommand{\Z}{\mathcal Z}
\newcommand{\Zh}{\widehat{\mathcal Z}}
\newcommand{\res}{\llcorner}

\title[]{Weyl law for the $p$-width of \(k\)-cycles}
\date{}

\author[]{Xiaotian Wu}
\address{Institute for Theoretical Sciences, Westlake University, Hangzhou, 310030, China}
\email{wuxiaotian@westlake.edu.cn}

\begin{document}
\begin{abstract}
Let \(\M^n\) be a compact connected Riemannian manifold possibly with boundary.
We prove that the \(p\)-width of \(k\)-cycles with coefficients in \(\mathbb{Z}_2\)
is asymptotic to \(a_{n,k}\Vol(\M)^{\frac{k}{n}}p^{\frac{n-k}{n}}\) for \(1\leq k\leq n-1\).
Here \(a_{n,k}\) is the Weyl constant of a Euclidean ball of unit volume.
The upper bound rests on
a deformation of families of cycles near the faces of a triangulation.
We first fill the boundaries of the local families in a thin neighborhood
of the faces.
We then deform the resulting cycles with a mass bound
independent of the mass of these fillings. The same deformation applies
in every positive cycle dimension below \(n\).
\end{abstract}
\maketitle

\section{Introduction}\label{sec:intro}

Let \((\M^n,g)\) be a compact connected Riemannian manifold with smooth,
possibly empty boundary. For \(1\leq k<n\) we consider mod-two \(k\)-cycles
relative to \(\partial\M\). In the minimax framework of Gromov~\cite{Gromov},
their \(p\)-width \(\omega_p^k(\M,g)\) is the infimum of the supremal
mass among admissible families detecting the \(p\)-th cup power of a class of
degree \(n-k\). See Definitions~\ref{def:sweep} and~\ref{def:width}.

Gromov~\cite{GromovWaists} suggested a Weyl asymptotic for families
of cycles. What is the leading term of \(\omega_p^k(\M,g)\) as \(p\to\infty\)?
Liokumovich, Marques, and Neves~\cite{LMN} proved the Weyl law for \(k=n-1\) on
compact Riemannian manifolds. For each \(1\leq k<n\), they also proved
the law on bounded Euclidean Lipschitz domains \(\Omega\) satisfying
\(H_j(\overline\Omega,\partial\Omega;\mathbb{Z}_2)=0\) for \(k<j<n\).
They asked whether the same formula, with the
Euclidean constant, holds on Riemannian manifolds in higher codimension. For \(k=1\), Guth and Liokumovich~\cite{GL} proved the
formula in dimension three, and Staffa~\cite{Staffa} extended it to
arbitrary ambient dimension.
We prove the Weyl law on compact Riemannian manifolds in the remaining cases
\(2\leq k\leq n-2\). Our argument applies to the full range
\(1\leq k\leq n-1\).

\begin{theorem}\label{thm:weyl}
Let \((\M^n,g)\) be a compact connected smooth Riemannian manifold
with possibly empty smooth boundary. For \(1\leq k\leq n-1\),
\begin{equation}\label{eq:weyl}
 \lim_{p\to\infty}p^{-\frac{n-k}{n}}\omega_p^k(\M,g)
 =a_{n,k}\Vol_g(\M)^{\frac{k}{n}},
\end{equation}
where \(a_{n,k}>0\) is the Weyl constant for the Euclidean ball of
unit volume.
\end{theorem}

We sketch the proof of Theorem~\ref{thm:weyl}.

\medskip
\noindent\emph{Step 1. Obtain the lower bound from disjoint balls.}
To use the packing argument of Liokumovich, Marques, and Neves~\cite{LMN}
for arbitrary intermediate relative homology, we pull back the detecting
class by a degree-one collapse \(\M\to S^n\). The collapse can be
supported in any of the disjoint interior balls \(B_1,\ldots,B_N\).
Hence their restrictions detect the same class on the parameter space.
For \(p_i\geq1\) with \(\sum_i p_i\leq p\), its cup powers give
\[
 \omega_p^k(\M,g)\geq\sum_{i=1}^N\omega_{p_i}^k(B_i).
\]
We choose nearly Euclidean balls covering all but an arbitrarily
small volume of \(\M\) and assign the
indices \(p_i\) in proportion to their volumes. The Euclidean Weyl law
then gives Proposition~\ref{prop:lower}.

\medskip
\noindent\emph{Step 2. Glue a Euclidean sweepout on a closed manifold.}
Suppose \(\M\) is closed. Fix \(0<\alpha<1\) and triangulate \(\M\)
by simplices with \((1+\alpha)\)-bi-Lipschitz parametrizations.
Following Liokumovich, Marques, and Neves~\cite{LMN}, join the disjoint
Euclidean models by thin tubes to form a domain \(\Omega\) homeomorphic
to a ball. Take a \(p\)-sweepout of \(\Omega\) with maximum
mass at most \(\omega_p^k(\Omega)+1\). Its restrictions, transferred
to the simplices of \(\M\), have total mass at most
\(L_p:=(1+\alpha)^k(\omega_p^k(\Omega)+1)\).
Their boundaries need not cancel. A collapse inside any one simplex
detects the class of the Euclidean sweepout, and each face occurs
twice in the sum of the simplex boundaries. These two facts allow us
to fill the sum of the boundary traces in any sufficiently small
\(\varrho\)-neighborhood of the faces. Proposition~\ref{prop:glue}
gives a \(p\)-sweepout of \(\M\) on a parameter space of dimension
\(m=(n-k)p\). By \eqref{eq:transf}, its mass outside this neighborhood
is at most \(L_p\).

\medskip
\noindent\emph{Step 3. Control the mass added by gluing.}
In codimension one the total face area bounds the mass of a mod-two
filling on the faces. For \(k<n-1\), a single face can carry
\(k\)-chains of arbitrarily large mass.
Proposition~\ref{prop:prep} adapts the localization of Guth and
Liokumovich~\cite{GL} to retain control of the exterior mass.
We cut each cycle in balls covering the \(\varrho\)-neighborhood,
contract the pieces radially, and include a correction on every
nonempty intersection of cutting balls. After summing modulo two,
each piece of the original cycle occurs through a single ordered
composition of contractions. If one contraction is complete, this
contribution vanishes since \(k>0\). By \eqref{eq:sel-dim}, the part
of the original cycle in the neighborhood that survives comes from
at most \(m\) exceptional balls of controlled total mass.

Iteration gives a bound independent of the mass of the filling.
For fixed \(0<\eta<1\), the resulting estimate in
Proposition~\ref{thm:reduce} and the Euclidean Weyl law give
\[
 \limsup_{p\to\infty}p^{-\frac{n-k}{n}}\omega_p^k(\M,g)
 \leq (1+\eta)(1+\alpha)^k a_{n,k}|\Omega|^{\frac{k}{n}}
       +O(\varrho^{\frac{k}{n}}).
\]
Here \(m^{(n-k-1)/(n-1)}=o(p^{(n-k)/n})\), and the implicit constant
depends on \(\M,k,\eta\) and the triangulation. Send \(\varrho\) to zero
with the triangulation fixed, then send the excess Euclidean volume to zero.
The model simplices have total volume at most \((1+\alpha)^n\Vol_g(\M)\).
Letting \(\eta,\alpha\downarrow0\) gives the sharp upper bound.

\medskip
\noindent\emph{Step 4. Pass to manifolds with boundary.}
Embed \((\M,g)\) isometrically in a closed \((N_\rho,g_\rho)\) of
volume less than \(\Vol_g(\M)+\rho\). Restricting sweepouts by
\eqref{eq:restr} gives \(\omega_p^k(\M,g)\leq\omega_p^k(N_\rho,g_\rho)\).
Letting \(\rho\downarrow0\) in the closed upper bound and applying
Proposition~\ref{prop:lower} proves Theorem~\ref{thm:weyl}.

\bigskip
The paper is organized as follows.
Section~\ref{sec:prelim} defines \(p\)-widths and constructs the Euclidean
comparison domain. Section~\ref{sec:lower} proves the lower bound.
We glue a sweepout in Section~\ref{sec:gluing} and control its mass
near the faces in Section~\ref{sec:reduce}. Section~\ref{sec:asymp}
deduces the upper bound, first on closed manifolds and then on
manifolds with boundary.

\section{Preliminaries}\label{sec:prelim}

\subsection{Relative cycles}

All chains, homology, and cohomology have coefficients in \(\mathbb{Z}_2\).
On a compact smooth manifold or compact Lipschitz polyhedron \(W\), let
\(\R_j(W;\mathbb{Z}_2)\) be the rectifiable \(j\)-chains of finite mass.
A rectifiable chain with boundary of finite mass is called
\emph{integral} or \emph{normal}. Write \(\I_j(W;\mathbb{Z}_2)\) for these chains.
The space of \(j\)-cycles is
\[
 \Z_j(W;\mathbb{Z}_2):=\{T\in\I_j(W;\mathbb{Z}_2):\partial T=0\}.
\]
For \(T\in\R_j(W;\mathbb{Z}_2)\), let \(\|T\|\) be its mass measure and
\(\Mass(T):=\|T\|(W)\). Write \(T\res E\) for its restriction to a Borel
set \(E\subset W\) and \(f_\#T\) for its \emph{pushforward} under a Lipschitz map \(f\). For
\(C\in\I_j(W;\mathbb{Z}_2)\), define its intrinsic flat norm by
\[
 \F_W(C):=\inf\{\Mass(A)+\Mass(B): A\in\I_j(W;\mathbb{Z}_2),\
                    B\in\I_{j+1}(W;\mathbb{Z}_2),\ C=A+\partial B\}.
\]
The space of \(k\)-cycles relative to \(\partial\M\) is
\[
 \Z_k(\M,\partial \M;\mathbb{Z}_2):=
 \{S\in\I_k(\M;\mathbb{Z}_2):\spt\partial S\subset\partial \M\}/\I_k(\partial \M;\mathbb{Z}_2).
\]
For closed \(\M\) this is \(\Z_k(\M;\mathbb{Z}_2)\). For classes
\([S],[T]\), the \emph{relative flat distance} and \emph{relative mass} are
\[
 \F_{\rm rel}([S],[T]):=\inf_Q\F_\M(S-T-Q),\qquad
 \Mass([T]):=\inf_Q\Mass(T-Q),
\]
where \(Q\) ranges over \(\I_k(\partial\M;\mathbb{Z}_2)\). The subscript
\(0\) denotes the flat path component of zero. Following Li and
Zhou~\cite{LiZhou}, call the rectifiable chain \(T^\circ:=T\res(\M\setminus\partial\M)\)
in \(\M\) the \emph{canonical representative} of \([T]\). This
restriction is additive and independent of the integral representative,
although \(\partial T^\circ\) can have infinite mass. By the relative
mass formula of Liokumovich, Marques, and Neves~\cite{LMN},
\[
 \Mass([S]-[T])=\Mass(S^\circ-T^\circ),\qquad
 \|[T]\|(E):=\|T^\circ\|(E)=\|T\|(E\setminus\partial\M)
\]
for Borel \(E\subset\M\). Thus
\(\big|\|[S]\|(E)-\|[T]\|(E)\big|\leq\|[S]-[T]\|(E)\).

\subsection{The \texorpdfstring{$p$}{p}-width of \texorpdfstring{\(k\)}{k}-cycles}\label{sub:widths}

By the isomorphism of Almgren~\cite{Almgren}, in the mod-two setting
used by Guth and Liokumovich~\cite{GL},
\(\Z_k(S^n;\mathbb{Z}_2)\) has the weak homotopy type of \(K(\mathbb{Z}_2,n-k)\).
Let \(u\) be the unique nonzero element of \(H^{n-k}(\Z_k(S^n;\mathbb{Z}_2);\mathbb{Z}_2)\).
Fix \(o\in S^n\). In an interior coordinate ball \(B\), take a smooth
degree-one map of the closed unit ball to \(S^n\) that equals \(o\)
near its boundary. Extending it by \(o\) outside \(B\) gives a
\emph{collapse} \(q:\M\to S^n\) with \(q_*[\M,\partial\M]=[S^n]\)
in \(H_n(S^n,\{o\};\mathbb{Z}_2)\). It induces the map of cycle spaces
\[
 q_\#:\Z_k(\M,\partial\M;\mathbb{Z}_2)_0\longrightarrow
 \Z_k(S^n;\mathbb{Z}_2),\qquad [T]\longmapsto q_\#T .
\]
Indeed \(q_\#Q=0\) for \(Q\in\I_k(\partial\M;\mathbb{Z}_2)\) since
\(k>0\). Also \(q_\#\partial T=0\). For \(k>1\) this follows by
dimension. For \(k=1\) the \emph{augmentation} of a zero-chain is
the sum of its coefficients in \(\mathbb{Z}_2\). A boundary has
augmentation zero, and all its points map to \(o\).
Applying \(q_\#\) to flat decompositions gives
\[
 \F_{S^n}(q_\#S-q_\#T)
 \leq\max\{\operatorname{Lip}(q)^k,\operatorname{Lip}(q)^{k+1}\}
       \F_{\rm rel}([S],[T]).
\]
Thus the pushforward is flat-continuous and defines
\[
 \lambda_{\M,k}:=(q_\#)^*u\in H^{n-k}(\Z_k(\M,\partial \M;\mathbb{Z}_2)_0;\mathbb{Z}_2).
\]

Moving the coordinate ball along a path gives homotopic collapses up
to a reflection of \(S^n\), which preserves \(u\). Thus \(\lambda_{\M,k}\)
is independent of the ball. On an \(n\)-ball, \(q_*\) is an isomorphism
on top relative homology. By naturality of Almgren's isomorphism,
\(q_\#\) is an isomorphism on \(\pi_{n-k}\), so \(\lambda_{\M,k}\) is
the class used by Liokumovich, Marques, and Neves~\cite{LMN}.

For \(N\geq1\), divide each coordinate interval of \([0,1]^N\) into the
same number of equal parts. By a \emph{finite cubical complex} we mean
a subcomplex \(X\) of such a grid. It consists of closed cells together
with all their faces. We identify \(X\) with their union and write
\(m=\dim X\) for the largest dimension of its cells.

\begin{definition}\label{def:sweep}
Let \(p\geq1\) be an integer and let \(X\) be a finite cubical complex.
A flat-continuous map \(\Phi:X\to\Z_k(\M,\partial\M;\mathbb{Z}_2)_0\)
is a \emph{\(p\)-sweepout} if
\[
 (\Phi^*\lambda_{\M,k})^p\ne0
 \quad\text{in }H^{(n-k)p}(X;\mathbb{Z}_2).
\]
\end{definition}

Write \(\dist_g\) for Riemannian distance and
\(B_\rho(z):=\{y\in\M:\dist_g(y,z)<\rho\}\) for the open ball. A flat-continuous family \(\Phi\)
with parameter space \(X\) has \emph{no concentration of mass} if
\begin{equation}\label{eq:no-conc}
 \lim_{\rho\downarrow0}
 \sup_{x\in X,\ z\in \M}\|\Phi(x)\|(B_\rho(z))=0.
\end{equation}
We call \(\Phi\) \emph{admissible} if it has no concentration of mass
and \(\sup_{x\in X}\Mass(\Phi(x))<\infty\). Let \(\mathcal P_p^k(\M)\)
denote the set of admissible \(p\)-sweepouts.

\begin{definition}\label{def:width}
Given an integer \(p\geq1\), define the \emph{\(p\)-width} of
\(k\)-cycles in \((\M,g)\) by
\[
 \omega_p^k(\M,g):=\inf_{\Phi\in\mathcal P_p^k(\M)}
              \sup_{x\in\operatorname{dom}\Phi}\Mass_g(\Phi(x)).
\]
\end{definition}

A \emph{Lipschitz domain} is a connected open set locally given,
in coordinates at its boundary, by the region above a Lipschitz
graph. For such a relatively compact domain \(\Omega\), in Euclidean
space or in a manifold, \(\Z_k(\Omega,\partial\Omega;\mathbb{Z}_2)\),
\(\lambda_{\Omega,k}\), and \(\omega_p^k(\Omega)\) refer to the pair
\((\overline\Omega,\partial\Omega)\) with its induced metric.
Liokumovich, Marques, and Neves~\cite{LMN} proved that for every bounded
Lipschitz domain \(\Omega\subset\mathbb R^n\) homeomorphic to a ball and
every \(1\leq k<n\),
\begin{equation}\label{eq:euc-law}
 \lim_{p\to\infty}p^{-\frac{n-k}{n}}\omega_p^k(\Omega)
 =a_{n,k}|\Omega|^{\frac{k}{n}},
\end{equation}
where \(|\Omega|\) denotes Euclidean volume. For a ball of unit volume
this limit is \(a_{n,k}\).

\subsection{Mass-continuous sweepouts}\label{sub:mass}

A family of cycles \(\Phi\) on \(X\) is \emph{mass-continuous} if
\(\Mass(\Phi(y)-\Phi(x))\to0\) as \(y\to x\) for each \(x\in X\).
The next lemma lets us compute the widths with such families and
prescribe the dimension of their parameter spaces.

\begin{lemma}\label{lem:detect}
For each integer \(p\geq1\), the infimum defining \(\omega_p^k(\M,g)\)
may be taken over mass-continuous \(p\)-sweepouts on connected
\((n-k)p\)-dimensional subcomplexes of cubical subdivisions of
\([0,1]^{2(n-k)p+1}\).
\end{lemma}

\begin{proof}
Fix an admissible \(p\)-sweepout \(\Phi\) on \(X\) and \(\varepsilon>0\).
The interpolation and flat homotopy criterion of Liokumovich, Marques,
and Neves~\cite{LMN} apply without homology vanishing, as Zhang and
Zhu~\cite{ZhangZhu} observe. The interpolation gives a mass-continuous
\(\Psi\) with \(\sup_X\Mass(\Psi)\leq\sup_X\Mass(\Phi)+\varepsilon\).
Its uniform flat distance from \(\Phi\) can be taken below the homotopy
threshold for \(X\), so \((\Psi^*\lambda_{\M,k})^p=(\Phi^*\lambda_{\M,k})^p\ne0\).
Conversely, a mass-continuous family on compact \(X\) has bounded mass.
For a finite mass \(\nu\)-net \(S_1,\ldots,S_l\) of its image,
\[
 \sup_{x,z}\|\Psi(x)\|(B_r(z))\leq
 \nu+\max_{i}\sup_z\|S_i\|(B_r(z)).
\]
The last term tends to zero since \(\M\) is compact and \(k>0\) makes
each \(\|S_i\|\) nonatomic. Let \(\nu\downarrow0\) to obtain \eqref{eq:no-conc}.

Choose \(z\in H_{(n-k)p}(X;\mathbb{Z}_2)\) pairing nontrivially with
\((\Psi^*\lambda_{\M,k})^p\). The cubical construction of
Staffa~\cite{Staffa} gives a subcomplex \(Y\) of the stated dimension
and ambient cube, and \(f:Y\to X\) with \(z\in f_*H_{(n-k)p}(Y;\mathbb{Z}_2)\).
Thus \(((\Psi\circ f)^*\lambda_{\M,k})^p\ne0\) on some component of \(Y\).
That component has dimension \((n-k)p\) and its maximum mass is at
most \(\sup_X\Mass(\Phi)+\varepsilon\). Let \(\varepsilon\downarrow0\)
and take the infimum over \(\Phi\).
\end{proof}

For a parameter cell \(\sigma\), write \(\sigma_0\) for its vertices.
For a map \(f\) on a set \(A\) into a metric space with distance \(d\),
write \(\operatorname{osc}_d(f|_A):=\sup_{x,y\in A}d(f(x),f(y))\).
In particular \(\operatorname{osc}_{\Mass}\) uses the distance
\((S,T)\mapsto\Mass(S-T)\) between chains.
For a map \(\phi\) from the vertices of a cubical complex to relative
cycles, its \emph{mass fineness} is the maximum of
\(\Mass(\phi(v)-\phi(w))\) over all pairs of adjacent vertices \(v,w\).
Its \emph{flat fineness} is the corresponding maximum in the flat metric.
Both are zero if the complex has no edges. Liokumovich, Marques, and
Neves~\cite{LMN} construct the following extension by interpolating
on the parameter cells.

\begin{lemma}\label{lem:alm}
Let \(\M\) be a compact Riemannian manifold with possibly empty smooth
boundary or a compact Lipschitz domain. Fix \(1\leq k<\dim\M\) and a
positive integer \(N\).
There exist \(\delta>0\) and \(C\geq1\) with the following property.
Let \(X\) be a subcomplex of a standard cubical subdivision of \([0,1]^N\),
with vertex set \(X_0\). If \(\phi:X_0\to\Z_k(\M,\partial\M;\mathbb{Z}_2)\)
has mass fineness \(\nu<\delta\), it admits a mass-continuous map \(\Phi:X\to\Z_k(\M,\partial\M;\mathbb{Z}_2)\)
with \(\Phi(v)=\phi(v)\) for every \(v\in X_0\). On each cell \(\sigma\)
of \(X\), the extension depends only on the values of \(\phi\) at the
vertices of \(\sigma\) and satisfies
\begin{equation}\label{eq:alm-ext}
 \sup_{x,y\in\sigma}\Mass(\Phi(x)-\Phi(y))\leq C\nu .
\end{equation}
\end{lemma}

\subsection{Triangulations and geodesic balls}\label{sub:geom}

A \emph{smooth triangulation} of \((\M^n,g)\) is a homeomorphism
from a finite complex of Euclidean simplices onto \(\M\) whose
restriction to each closed simplex is a smooth embedding extending
smoothly to a neighborhood in its affine span. For every \(0<\alpha<1\),
Bowditch~\cite{Bowditch} gives such a triangulation of a closed manifold
with \((1+\alpha)\)-bi-Lipschitz simplex maps for the intrinsic path metrics.

A ball is \emph{strongly convex} if each pair of its points has a unique
minimizing geodesic in \(\M\) and this geodesic lies in the ball.
The \emph{convexity radius} is the supremum of the \(r>0\) such that
every \(B_s(z)\) with \(z\in\M\) and \(0<s<r\) is strongly convex.
It is positive on a closed manifold.

\subsection{The Euclidean comparison domain}

Staffa~\cite{Staffa} takes disjoint translates of the simplex models.
Liokumovich, Marques, and Neves~\cite{LMN} join successive regions by
tubes of arbitrarily small total volume to obtain a Lipschitz domain.
For simplices we can choose the attachments so that the domain is a ball.

\begin{lemma}\label{sub:model}
Let \(E_1,\ldots,E_N\) be the interiors of Euclidean \(n\)-simplices,
where \(n\geq2\). For every \(\rho>0\), their closures admit pairwise
disjoint translates contained in a bounded Lipschitz domain
\(\Omega_\rho\subset\mathbb R^n\) homeomorphic to an open \(n\)-ball, with
\[
 0\leq |\Omega_\rho|-\sum_{i=1}^N|E_i|<\rho .
\]
\end{lemma}

\begin{proof}
Put \(V_0:=\sum_i|E_i|\). Dilate each closed simplex about its
barycenter by a factor \(s>1\) with \((s^n-1)V_0<\rho/2\). Translate
the enlargements into disjoint successive slabs with their barycenters
on a common axis. Choose its direction so that both rays from each
barycenter meet facet interiors. Each original closed
simplex lies in the interior of its enlargement.

Write \(t\) for the axial coordinate and \(y\) for the orthogonal
coordinate. For \(|y|\leq\delta\) with \(\delta\) small, the line at
\(y\) meets enlargement \(i\) in an interval
\([h_i^-(y),h_i^+(y)]\) with affine endpoints on the chosen facets.
Between enlargements \(i\) and \(i+1\) insert the tube
\[
 \{(y,t): |y|\leq\delta,\ h_i^+(y)\leq t\leq h_{i+1}^-(y)\}.
\]
Its volume is the integral of \(h_{i+1}^--h_i^+\) over
\(\{|y|\leq\delta\}\). Choose \(\delta\) so that the total tube volume
is less than \(\rho/2\). The cylinder sides meet the facets transversely,
so the boundary of the union is Lipschitz. Each enlargement, with the
two attaching disks as ends, is homeomorphic to a solid cylinder
with its end disks. Indeed, project its boundary radially from the
barycenter to the sphere. On each meridian, rescale the polar angle
linearly between the poles and the two disk rims to send the rims to
latitudes of polar angle \(\pi/4\) and \(3\pi/4\). The angles at the
rims depend continuously on the meridian, and the map extends radially.
Thus, with \(D\) the closed unit \((n-1)\)-disk, the enlargements and
tubes are copies of \(D\times[0,1]\) glued end to end.
Their union is homeomorphic to \(D\times[0,2N-1]\), a closed \(n\)-ball.
Its interior \(\Omega_\rho\) contains every \(\overline E_i\), and
\[
 V_0\leq|\Omega_\rho|\leq s^nV_0+\rho/2<V_0+\rho . \qedhere
\]
\end{proof}

For a triangulation as in Section~\ref{sub:geom}, the
\(n\)-Jacobian bounds on the open simplex models \(E_i\) give
\((1+\alpha)^{-n}\Vol_g(\M)\leq\sum_i|E_i|\leq(1+\alpha)^n\Vol_g(\M)\),
since the faces have zero \(n\)-volume. Lemma~\ref{sub:model} now gives
\begin{equation}\label{eq:mod-vol}
 (1+\alpha)^{-n}\Vol_g(\M)\leq|\Omega_\rho|
 \leq(1+\alpha)^n\Vol_g(\M)+\rho .
\end{equation}

\section{The lower bound}\label{sec:lower}

Liokumovich, Marques, and Neves~\cite{LMN} assume that
\(H_j(\M,\partial\M;\mathbb{Z}_2)=0\) for \(k<j<n\). Under this
assumption the zero component of the relative cycle space has the weak
homotopy type of \(K(\mathbb{Z}_2,n-k)\). The collapse \(q\) of
Section~\ref{sub:widths} has degree one on top relative homology, so
Almgren's isomorphism identifies \((q_\#)_*\) on \(\pi_{n-k}\) with
an isomorphism. Thus \(\lambda_{\M,k}=(q_\#)^*u\) recovers their
class. To prove the lower bound in general, we use this pullback to
compare restrictions even when the intermediate groups are nonzero.

\begin{proposition}\label{prop:lower}
Let \((\M^n,g)\) be a compact connected smooth Riemannian manifold
with possibly empty smooth boundary. For every \(1\leq k\leq n-1\),
\begin{equation}\label{eq:lower}
 \liminf_{p\to\infty}p^{-\frac{n-k}{n}}\omega_p^k(\M,g)
 \geq a_{n,k}\Vol_g(\M)^{\frac{k}{n}}.
\end{equation}
\end{proposition}

\begin{proof}
We restrict a sweepout to disjoint balls and use its detecting class
to obtain the local mass bounds at a common parameter.

\medskip
\noindent\emph{Step 1. Restriction preserves the detecting class.}
Let \(B\) be a connected Lipschitz domain compactly contained in the
interior of \(\M\), and let \(\Phi:X\to\Z_k(\M,\partial\M;\mathbb{Z}_2)_0\) be a
mass-continuous family on a finite cubical complex \(X\).
For \(\zeta,h>0\) we construct a mass-continuous family
\(\Psi_B:X\to\Z_k(B,\partial B;\mathbb{Z}_2)_0\) such that
\begin{equation}\label{eq:restr}
 \Mass(\Psi_B(x))\leq(1+\zeta)^k\|\Phi(x)\|(B)+h,\qquad
 \Psi_B^*\lambda_{B,k}=\Phi^*\lambda_{\M,k}.
\end{equation}

Choose a degree-one collapse \(q:B\to S^n\) supported in an interior
ball and denote its constant extension to \(\M\) by \(\bar q\).
Following Liokumovich, Marques, and Neves~\cite{LMN}, use the smooth
inward transverse field of Hofmann, Mitrea, and Taylor~\cite{HMT} near
\(\partial B\). Cut it off before it reaches the ball supporting \(q\).
Let \(F_t\) be its time-\(t\) flow and put \(B_t:=F_t(B)\). Choose \(a>0\)
small enough that \((z,t)\mapsto F_t(z)\) is bi-Lipschitz from
\(\partial B\times[0,a]\) onto \(\overline B\setminus B_a\) and
\(\operatorname{Lip}(F_t^{-1})\leq1+\zeta\) for \(0\leq t\leq a\).
Set \(r(F_t(z)):=t\), \(r=a\) on \(B_a\), and \(r=0\) on \(\M\setminus B\).
Then \(B_t=\{r>t\}\subset B\) for \(0<t<a\).
Given \(\nu>0\), subdivide \(X\) so that the mass oscillation of
\(\Phi\) on each cell is at most \(\nu\). For each vertex \(v\),
choose an integral representative \(T_v\) of \(\Phi(v)\) and an
integral chain \(A_v\) with \(\partial A_v=T_v\) modulo chains on
\(\partial\M\). Such a filling exists since \(\Phi(v)\) lies in the
zero component. Applying the slicing theorem of Federer~\cite{Federer}
with the function \(r\) to the finitely many chains \(T_v,A_v\) gives a common
\(t\in(0,a)\) for which their restrictions to \(B_t\) are integral and
\[
 \partial(A_v\res B_t)-T_v\res B_t\in\I_k(\partial B_t;\mathbb{Z}_2).
\]
Thus \(S_v:=[(F_t^{-1})_\#(T_v\res B_t)]\) is a relative boundary on
\(B\). Restriction to \(B_t\) sees only the canonical representatives.
For adjacent vertices \(v,w\) we have
\[
 \Mass(S_v)\leq(1+\zeta)^k\|\Phi(v)\|(B),\qquad
 \Mass(S_v-S_w)\leq(1+\zeta)^k\nu .
\]
For small \(\nu\), Lemma~\ref{lem:alm} extends these values to \(\Psi_B\).
If \(x\) and \(v\) are in the same cell, then
\(\Mass(\Psi_B(x)-S_v)\leq C(1+\zeta)^k\nu\) and
\(\|\Phi(v)\|(B)\leq\|\Phi(x)\|(B)+\Mass(\Phi(x)-\Phi(v))\). Hence
\[
 \Mass(\Psi_B(x))\leq(1+\zeta)^k
       \bigl(\|\Phi(x)\|(B)+(C+1)\nu\bigr).
\]
Choose \((1+\zeta)^k(C+1)\nu<h\). At every vertex
\(q_\# S_v=\bar q_\#\Phi(v)\), since \(F_t\) fixes the ball
supporting \(q\) and \(k>0\). Comparing both families with this
common value gives
\[
 \F_{S^n}\bigl(q_\#\Psi_B(x)-\bar q_\#\Phi(x)\bigr)
 \leq \bigl(\operatorname{Lip}(q)^k C(1+\zeta)^k+
              \operatorname{Lip}(\bar q)^k\bigr)\nu .
\]
Taking this bound below the flat homotopy threshold makes the two maps
flat-homotopic. Pulling back \(u\) gives the class identity in \eqref{eq:restr}.

\medskip
\noindent\emph{Step 2. Widths on disjoint balls.}
We use the cup-product argument of Guth~\cite{Guth} and Liokumovich,
Marques, and Neves~\cite{LMN}. Let \(\Phi:X\to\Z_k(\M,\partial\M;\mathbb{Z}_2)_0\)
be a mass-continuous \(p\)-sweepout and put \(\alpha:=\Phi^*\lambda_{\M,k}\).
For disjoint interior balls \(B_i\) and integers \(p_i\geq1\) with
\(s:=\sum_{i=1}^N p_i\leq p\), fix \(\zeta,h>0\) and apply Step~1 to each ball.
Suppose the open sets
\(U_i:=\{x:\Mass(\Psi_{B_i}(x))<\omega_{p_i}^k(B_i)\}\) cover \(X\).
Subdivide until every closed cell lies in some \(U_i\), and let \(K_i\)
be the union of the closed cells contained in \(U_i\). On each nonempty
\(K_i\) the family is mass-continuous with maximum mass strictly below
\(\omega_{p_i}^k(B_i)\). By Definition~\ref{def:width} and \eqref{eq:restr},
\[
 \alpha^{p_i}|_{K_i}
   =\bigl((\Psi_{B_i}|_{K_i})^*\lambda_{B_i,k}\bigr)^{p_i}=0 .
\]
By exactness for the pair \((X,K_i)\), lift \(\alpha^{p_i}\) to a class
\(\beta_i\in H^{(n-k)p_i}(X,K_i;\mathbb{Z}_2)\). The relative cup product
\(\beta_1\smile\cdots\smile\beta_N\) belongs to
\(H^{(n-k)s}(X,\bigcup_i K_i;\mathbb{Z}_2)=0\). Its image in absolute
cohomology is \(\alpha^s\), contradicting
\(\alpha^p=\alpha^s\smile\alpha^{p-s}\ne0\).

Hence some \(x\) lies outside every \(U_i\). At this parameter,
\eqref{eq:restr} and disjointness give
\[
 \sum_{i=1}^N\omega_{p_i}^k(B_i)
 \leq\sum_{i=1}^N\Mass(\Psi_{B_i}(x))
 \leq(1+\zeta)^k\Mass(\Phi(x))+Nh .
\]
Bound \(\Mass(\Phi(x))\) by \(\sup_X\Mass(\Phi)\), let \(h,\zeta\downarrow0\),
and take the infimum using Lemma~\ref{lem:detect}. This gives
\begin{equation}\label{eq:packing}
 \omega_p^k(\M,g)\geq\sum_{i=1}^N\omega_{p_i}^k(B_i).
\end{equation}

\medskip
\noindent\emph{Step 3. The Euclidean limit.}
Fix \(0<\varepsilon<1\). Interior normal balls whose coordinate maps
are \((1+\varepsilon)\)-bi-Lipschitz onto Euclidean balls form a
Vitali cover of the interior of \(\M\). Since \(\partial\M\) has zero
\(n\)-volume, we may choose a finite disjoint subcollection
\(B_1,\ldots,B_N\) whose volumes \(v_i:=\Vol_g(B_i)\) satisfy
\(V:=\sum_i v_i\geq(1-\varepsilon)\Vol_g(\M)\).
Let \(E_i\) be the Euclidean image of
\(B_i\), with Euclidean volume \(|E_i|\). Pushing sweepouts forward
by the coordinate map preserves the detecting class by the local
collapse definition and multiplies mass by at most
\((1+\varepsilon)^k\). Hence, for each integer \(q\geq1\),
\[
 \omega_q^k(B_i)\geq(1+\varepsilon)^{-k}\omega_q^k(E_i),
 \qquad |E_i|\geq(1+\varepsilon)^{-n}v_i .
\]

Set \(d:=(n-k)/n\) and \(p_i:=\lfloor p v_i/V\rfloor\) as in the
volume allocation of Liokumovich, Marques, and Neves~\cite{LMN}.
Then \(\sum_i p_i\leq p\) and \(p_i/p\to v_i/V>0\), so all \(p_i\)
tend to infinity. Equations~\eqref{eq:packing} and~\eqref{eq:euc-law} give
\begin{align*}
 \liminf_{p\to\infty}p^{-d}\omega_p^k(\M,g)
 &\geq (1+\varepsilon)^{-k}\sum_{i=1}^N
       \lim_{p\to\infty}
       \left(\frac{p_i}{p}\right)^d
       \frac{\omega_{p_i}^k(E_i)}{p_i^d}\\
 &= (1+\varepsilon)^{-k}a_{n,k}
       \sum_{i=1}^N (v_i/V)^d |E_i|^{k/n}\\
 &\geq (1+\varepsilon)^{-2k} a_{n,k} V^{-d}
       \sum_{i=1}^N v_i
  = (1+\varepsilon)^{-2k}a_{n,k} V^{k/n}.
\end{align*}
The last line uses \(d+k/n=1\). Substituting
\(V\geq(1-\varepsilon)\Vol_g(\M)\) and letting \(\varepsilon\downarrow0\)
gives the asserted lower bound.
\end{proof}

\section{Gluing the pieces of a Euclidean sweepout}\label{sec:gluing}

For the upper bound, we construct a \(p\)-sweepout of the manifold by
gluing the restrictions of a single Euclidean sweepout. At each parameter
we transfer the restrictions to the simplices of the manifold and fill
the sum of their boundary traces near the faces. This preserves the
detecting class and controls the mass outside that neighborhood.

Let \((\M^n,g)\) be closed and connected, and fix \(1\leq k\leq n-1\)
and \(0<\alpha<1\). Choose a smooth triangulation as in
Section~\ref{sub:geom}. Let \(F_i\) parametrize the \(i\)th closed
\(n\)-simplex by its Euclidean model, and let \(E_i\) be the interior
of that model. The open simplex in \(\M\) is \(U_i:=F_i(E_i)\), and
\(F_i:\overline E_i\to\overline U_i\) is \((1+\alpha)\)-bi-Lipschitz.
We call the closed simplices \(\overline U_i\) the \emph{chambers}.

Fix \(\rho>0\) and take the comparison domain \(\Omega_\rho\) from
Lemma~\ref{sub:model}. We continue to write \(E_i\) for the translated
models, so that their closures are pairwise disjoint subsets of
\(\Omega_\rho\). On each model we precompose \(F_i\) with the inverse
translation, keeping \(F_i(E_i)=U_i\).

For each integer \(p\geq1\), use Lemma~\ref{lem:detect} to choose a
mass-continuous \(p\)-sweepout
\(\Phi_{\Omega_\rho,p}:X_p\to\Z_k(\bar\Omega_\rho,\partial\Omega_\rho;\mathbb{Z}_2)_0\)
with \(\dim X_p=(n-k)p\) and
\begin{equation}\label{eq:e-mass}
 \sup_{x\in X_p}\Mass(\Phi_{\Omega_\rho,p}(x))\leq\omega_p^k(\Omega_\rho)+1 .
\end{equation}
Let \(\Sigma:=\bigcup_i\partial U_i\) and fix \(\varrho_{\max}>0\) smaller than the convexity radius of \((\M,g)\). For
\(0<\varrho_0<\varrho_{\max}/4\), denote the closed
\(\varrho_0\)-neighborhood of the simplex faces by
\[
 K_{\varrho_0}:=\{z\in\M:\dist_g(z,\Sigma)\leq\varrho_0\}.
\]

\begin{proposition}\label{prop:glue}
With \(\Omega_\rho\), \(\Phi_{\Omega_\rho,p}\), and \(K_{\varrho_0}\)
as above, there is a mass-continuous
\(p\)-sweepout \(\Phi_p:X_p\to\Z_k(\M;\mathbb{Z}_2)_0\) such that
\begin{subequations}
 \begin{align}
  \Phi_p^*\lambda_{\M,k}
     &=\Phi_{\Omega_\rho,p}^*\lambda_{\Omega_\rho,k},
       \label{eq:pull}\\
  \sup_{x\in X_p}\|\Phi_p(x)\|(\M\setminus K_{\varrho_0})
     &\leq (1+\alpha)^k\bigl(\omega_p^k(\Omega_\rho)+1\bigr)=:L_p .
       \label{eq:transf}
 \end{align}
\end{subequations}
\end{proposition}

\subsection{Boundary traces}\label{sub:trace}

Each chamber is a compact bi-Lipschitz \(n\)-ball. Given such a ball
\(\overline U\) with interior \(U\) and \(1\leq k<n\), set
\[
 \mathcal C_k(\overline U;\mathbb{Z}_2):=
 \{T\in\R_k(\overline U;\mathbb{Z}_2):
           (\partial T)|_U=0,\ \|T\|(\partial U)=0\}.
\]
If \(S\) is an ambient \(k\)-cycle, then \(S\res U\) belongs to this
space. It agrees with \(S\) in \(U\) and has zero multiplicity on
\(\partial U\). Its boundary can have infinite mass.
For a compact smooth manifold or compact Lipschitz polyhedron \(W\),
write \(\Zh_j(W;\mathbb{Z}_2)\) for the completion of
\(\Z_j(W;\mathbb{Z}_2)\) in the intrinsic flat norm \(\F_W\).

Choose \(a>0\) and parametrize a closed neighborhood of \(\partial U\) in
\(\overline U\) by a bi-Lipschitz map
\[
 \Theta:\partial U\times[0,a]\longrightarrow\overline U,\qquad
 \Theta(z,0)=z,\qquad \Theta(z,t)\in U\quad(0<t\leq a).
\]
For example, let \(\varphi:\overline B^n\to\overline U\) be a bi-Lipschitz
parametrization by the closed unit ball. For \(0<a<1\), the formula
\(\Theta(z,t):=\varphi((1-t)\varphi^{-1}(z))\) parametrizes the image under
\(\varphi\) of the closed annulus \(\{y\in\overline B^n:1-a\leq |y|\leq1\}\).
Set \(r(\Theta(z,t)):=t\) and extend \(r\) by \(a\) to the rest of \(\overline U\).
The first coordinate of \(\Theta^{-1}\) gives the Lipschitz projection
\[
 \pi:\Theta(\partial U\times[0,a])\longrightarrow\partial U,\qquad
 \pi(\Theta(z,t)):=z .
\]

For \(T\in\mathcal C_k(\overline U;\mathbb{Z}_2)\) and
\(0<t<a\), let \(T_t:=T\res\{r>t\}\). Call \(t\) a \emph{good level}
for \(T\) if \(T_t\) is integral and \(\|T\|(\{r=t\})=0\).
At a good level, \(\partial T_t\) is a \((k-1)\)-cycle supported on
\(\{r=t\}=\Theta(\partial U\times\{t\})\). Composing its parametrizations
with \(\pi\) and counting multiplicities modulo two gives its pushforward
\(\pi_\#(\partial T_t)\in\Z_{k-1}(\partial U;\mathbb{Z}_2)\).
The \emph{boundary trace} of \(T\) is
\begin{equation}\label{eq:trace}
 \tr_U T:=\lim_{\substack{t\downarrow0\\t\ \mathrm{good}}}
            \pi_\#(\partial T_t)
            \quad\text{in }\Zh_{k-1}(\partial U;\mathbb{Z}_2).
\end{equation}
Lemma~\ref{lem:trace} proves that this limit exists and that its pushforward to \(\overline U\)
equals \(\partial T\). In Lemma~\ref{prop:close} we fill the sum of the
chamber traces to close the chamber chains.

By the completeness and approximation results of De Pauw andx
Hardt~\cite{DePauwHardt}, \(\R_j(W;\mathbb{Z}_2)\) is the mass completion
of \(\I_j(W;\mathbb{Z}_2)\). Here \(W\) admits a bi-Lipschitz embedding in
Euclidean space with a Lipschitz retraction from a neighborhood onto \(W\).
Their approximating Lipschitz chains can be taken in this neighborhood and
pushed forward by the retraction.

For \(j\geq1\), the boundary extends continuously as
\begin{equation}\label{eq:bdry}
 \partial:\R_j(W;\mathbb{Z}_2)\longrightarrow\Zh_{j-1}(W;\mathbb{Z}_2),
 \qquad
 \F_W(\partial S-\partial T)\leq\Mass(S-T).
\end{equation}
Explicitly, if \(T_m\in\I_j(W;\mathbb{Z}_2)\) and
\(\Mass(T_m-T)\to0\), put \(\partial T:=\lim_m\partial T_m\) in the
intrinsic flat metric. For any two such approximations \(T_m,S_l\), the inequality
\(\F_W(\partial T_m-\partial S_l)\leq\Mass(T_m-S_l)\) shows existence
and independence of the approximation. The kernel is \(\Z_j(W;\mathbb{Z}_2)\), since a rectifiable
chain with zero boundary is normal. In particular \(\Z_j(W;\mathbb{Z}_2)\) is
complete in the mass metric.
To identify the homotopy class of a family of traces, we need Almgren's
isomorphism for the completed cycle space.

\begin{lemma}\label{lem:compl}
The inclusion \(\Z_j(W;\mathbb{Z}_2)\to\Zh_j(W;\mathbb{Z}_2)\) is a weak homotopy
equivalence. Almgren's isomorphisms extend naturally to
the completed cycle spaces.
\end{lemma}
\begin{proof}
On a closed smooth manifold, apply the local extension argument of
Almgren~\cite{Almgren} with the mod-two fillings and interpolation of
Liokumovich, Marques, and Neves~\cite{LMN}. For each \(m\geq0\) and
\(\varepsilon>0\), an \(S^m\)-family of integral cycles in a sufficiently
small flat ball about zero extends over \(D^{m+1}\) in the flat
\(\varepsilon\)-ball about zero. Choose a compact smooth neighborhood of
\(W\) in the domain of its Lipschitz retraction. Its double retracts
onto \(W\) by folding and then retracting. Both inclusion and retraction
induce Lipschitz maps in the intrinsic flat norms, so the extension
property passes to \(W\).

Translation makes the radii independent of the center. Since integral
cycles are dense in their completion, the criterion of
Toru\'nczyk~\cite{Torunczyk} gives the weak homotopy equivalence.
Naturality follows because inclusions commute with Lipschitz pushforward.
\end{proof}

\begin{lemma}\label{lem:trace}
Let \(\overline U\) be a compact bi-Lipschitz \(n\)-ball with interior
\(U\) and let \(1\leq k<n\). For every \(T\in\mathcal C_k(\overline U;\mathbb{Z}_2)\),
almost every \(t\in(0,a)\) is a good level and the limit in
\eqref{eq:trace} exists. It defines an additive map
\[
 \tr_U:\mathcal C_k(\overline U;\mathbb{Z}_2)\longrightarrow
                    \Zh_{k-1}(\partial U;\mathbb{Z}_2)_0
\]
such that, for the inclusion \(i:\partial U\to\overline U\),
\[
 i_\#\tr_U T=\partial T,\qquad
 \F_{\partial U}(\tr_U S-\tr_U T)\leq C_U\Mass(S-T).
\]
For zero-cycles, the subscript zero means even augmentation.
\end{lemma}

\begin{proof}
\emph{Step 1. Convergence on \(\partial U\).}
Since \(T\) is locally a normal cycle in \(U\), the slicing theorem of
Federer~\cite{Federer} gives \(T_t\in\I_k(\overline U;\mathbb{Z}_2)\)
for almost every \(t\in(0,a)\). The finite measure \(\|T\|\) charges at
most countably many level sets, so almost every level is good. At each
good level put \(b_t:=\partial T_t\) and \(\beta_t:=\pi_\#b_t\).
The slicing inequality gives
\[
 \int_0^a\Mass(b_t)\,dt
 \leq C\|T\|(\{0<r<a\}).
\]
For good levels \(s<t\), \(T_s-T_t=T\res\{s<r<t\}\). Thus
\begin{align*}
 \beta_s-\beta_t&=\partial\pi_\#(T\res\{s<r<t\}),\\
 \F_{\partial U}(\beta_s-\beta_t)
    &\leq \operatorname{Lip}(\pi)^k\|T\|(\{s<r<t\}).
\end{align*}
Since \(\|T\|(\{0<r<t\})\to0\) as \(t\downarrow0\), the limit
\(b:=\tr_U T\) in \eqref{eq:trace} exists. For each good \(t\),
letting \(s\downarrow0\) in the first identity gives
\begin{equation}\label{eq:tr-cut}
 b-\beta_t=\partial\pi_\#(T\res\{0<r<t\}).
\end{equation}
The slicing inequality gives a good \(t\in(a/2,a)\) with
\(\Mass(b_t)\leq 2C\Mass(T)/a\). Hence
\[
 \F_{\partial U}(b)\leq \operatorname{Lip}(\pi)^{k-1}\Mass(b_t)
      +\operatorname{Lip}(\pi)^k\|T\|(\{0<r<t\})\leq C_U\Mass(T).
\]
Taking levels good for \(S,T,S+T\) in \eqref{eq:trace} proves
additivity. Applying the bound to \(S-T\) gives the stated estimate.

\smallskip
\noindent\emph{Step 2. Identification with the boundary in \(\overline U\).}
If \(T\) is integral, then at each good \(t\) the chain
\(T\res\{0<r<t\}=T-T_t\) projects to a chain in \(\partial U\)
with boundary \(\partial T-\beta_t\), since \(\pi\) fixes \(\partial U\).
Substitution in \eqref{eq:tr-cut} gives \(\tr_U T=\partial T\),
with \(\partial T\) viewed as a cycle in \(\partial U\).

For general \(T\), integrability of \(t\mapsto\Mass(b_t)\) gives good levels
\(t_j\downarrow0\) with \(t_j\Mass(b_{t_j})\to0\). Otherwise its integral
would dominate a positive multiple of \(\int_0^a \frac{dt}{t}\).
For good \(t\), let \(K_t b_t\) be the pushforward of \([0,1]\times b_t\)
under the map \((s,\Theta(z,t))\mapsto\Theta(z,(1-s)t)\).
The homotopy formula gives
\begin{equation}\label{eq:tr-hom}
 \partial K_t b_t=i_\#\beta_t-b_t,\qquad
 \Mass(K_t b_t)\leq Ct\Mass(b_t).
\end{equation}
The integral chains \(T_{t_j}+K_{t_j}b_{t_j}\) have boundary
\(i_\#\beta_{t_j}\) and zero \(k\)-mass on \(\partial U\). They converge
in mass to \(T\), since
\[
 \Mass(T-T_{t_j}-K_{t_j}b_{t_j})
 \leq \|T\|(\{0<r\leq t_j\})+Ct_j\Mass(b_{t_j})\longrightarrow0 .
\]
By \eqref{eq:bdry}, \(\partial T=\lim_{j\to\infty}i_\#\beta_{t_j}=i_\#b\).
Every choice of inward coordinates gives the usual boundary on these
integral chains. By continuity from Step~1, \(\tr_U T\) is independent
of \(\Theta\). For \(k>1\), \(H_{k-1}(\partial U;\mathbb{Z}_2)=0\), so
Lemma~\ref{lem:compl} gives just one path component in the completed cycle space.
For \(k=1\), the same lemma gives two path components since \(\partial U\) is
connected. An integral zero-cycle of odd augmentation has flat norm at least
one, since in every flat decomposition its zero-dimensional term has odd
augmentation. Thus augmentation extends continuously to the completion and
distinguishes its two components. Each \(\beta_t\) has even augmentation,
so its limit lies in the zero component.
\end{proof}

Let \(q:\overline U\to S^n\) be a Lipschitz map of relative degree one
modulo two that is constant on a neighborhood of \(\partial U\) in \(\overline U\).
For
\(T\in\mathcal C_k(\overline U;\mathbb{Z}_2)\), the chain \(q_\#T\) is an
ordinary normal cycle since it equals \(q_\#T_t\) at every
sufficiently small good level. For \(k=1\), the collapsed
boundary is zero because its augmentation is even.

\begin{lemma}\label{lem:tr-cl}
Let \(v\) be the generator of
\(H^{n-k}(\Zh_{k-1}(\partial U;\mathbb{Z}_2)_0;\mathbb{Z}_2)\).
For every mass-continuous map \(\Phi:X\to\mathcal C_k(\overline U;\mathbb{Z}_2)\),
\[
 (q_\#\circ\Phi)^*u=(\tr_U\circ\Phi)^*v.
\]
\end{lemma}

\begin{proof}
Using the parametrization \(\varphi:\overline B^n\to\overline U\) above,
define \(h_s(z):=\varphi((1-s)\varphi^{-1}(z))\)
for \(0\leq s\leq1\), and write \(h(s,z)=h_s(z)\). For an integral chain
\(A\) in \(\partial U\), define its cone by
\[
 CA:=h_\#([0,1]\times A),
\]
where \([0,1]\) carries its fundamental chain. The Lipschitz bound gives
\(\Mass(CA)\leq c_U\Mass(A)\).
With \(\mathbb{Z}_2\) coefficients, the homotopy formula gives
\(\partial CA+C\partial A=i_\#A\) when
\(A\) has positive dimension or is a zero-chain of even augmentation.
In particular \(\partial Cb=i_\#b\) for cycles in the zero component.
If \(b-b'=A+\partial B\) is a flat decomposition in \(\partial U\),
then \(C(b-b')=CA+i_\#B-\partial CB\). Taking the infimum gives
\[
 \F_{\overline U}(Cb-Cb')\leq C_U\F_{\partial U}(b-b').
\]
For a completed cycle \(b\), define \(Cb\) as the limit of the cones
on integral approximations in the \(\F_{\overline U}\)-completion of
\(\I_k(\overline U;\mathbb{Z}_2)\). Since \(q\) is constant on \(\partial U\),
\(q_\#Cb\) is a cycle for each integral \(b\) in the zero component.
Its continuous extension is
\[
 J:\Zh_{k-1}(\partial U;\mathbb{Z}_2)_0\longrightarrow
 \Zh_k(S^n;\mathbb{Z}_2),\qquad J(b):=q_\#Cb .
\]
We use \(u\) also for the class on the completion corresponding to
\(u\) under Lemma~\ref{lem:compl}.
Under Almgren's isomorphism the map on \(\pi_{n-k}\) sends
\([\partial U]\) to \([S^n]\). Indeed, coning the entries of an
Almgren chain map for a generating sphere gives relative entries
in \(\overline U\), since \(\partial CA+C\partial A=i_\#A\). Their top
chain is the cone on \([\partial U]\), which represents
\([\overline U,\partial U]\). Applying \(q_\#\) gives degree one. Since both
spaces have the weak homotopy type of \(K(\mathbb{Z}_2,n-k)\) by
Lemma~\ref{lem:compl}, \(J^*u=v\).

Put \(b:=\tr_U\circ\Phi\). For each \(x\in X\), apply the approximation in
Lemma~\ref{lem:trace} to the chain \(T:=\Phi(x)\). By \eqref{eq:tr-hom} and the flat
continuity of \(C\), the normal cycles \(T_{t_j}+K_{t_j}b_{t_j}-C\beta_{t_j}\)
converge flatly to \(\Phi(x)-Cb(x)\). Thus \(x\mapsto\Phi(x)-Cb(x)\) is a
flat-continuous family in \(\Zh_k(\overline U;\mathbb{Z}_2)\).
The homotopy formula gives joint flat continuity of
\((s,A)\mapsto h_{s\#}A\) on normal cycles. The uniform Lipschitz
bound for \(h_s\) extends this continuity to the completion. Hence
\[
 (x,s)\longmapsto q_\#h_{s\#}\bigl(\Phi(x)-Cb(x)\bigr)+J(b(x))
\]
is a flat homotopy from \(q_\#\circ\Phi\) to \(J\circ b\). It follows that
\[
 (q_\#\circ\Phi)^*u=b^*(J^*u)=(\tr_U\circ\Phi)^*v .\qedhere
\]
\end{proof}

\begin{samepage}
\subsection{Filling a family of cycles continuously}\label{sub:fill}

In the gluing construction, the sum of the boundary traces is
flat-homotopic to zero in a compact smooth domain \(V\subset\M\)
whose interior contains the simplex faces. For the exterior mass bound
in Proposition~\ref{prop:glue}, we need a mass-continuous family of
fillings supported in \(V\).

\begin{lemma}\label{lem:fill}
Let \(V\) be a compact smooth Riemannian manifold with possibly empty
boundary. Let \(X\) be a finite cubical complex and fix \(1\leq k<\dim V\).
For every \(\varepsilon>0\) there is \(\delta>0\) such that every
flat-continuous family \(b:X\to\Zh_{k-1}(V;\mathbb{Z}_2)\) with
\(\sup_{x\in X}\F_V(b(x))<\delta\) has a mass-continuous filling
\(H:X\to\R_k(V;\mathbb{Z}_2)\) satisfying
\[
 \partial H(x)=b(x)\quad(x\in X),\qquad
 \sup_{x\in X}\Mass(H(x))<\varepsilon.
\]
Consequently, every flat-continuous family
\(b:X\to\Zh_{k-1}(V;\mathbb{Z}_2)\) that is flat-homotopic to the zero
family has a mass-continuous filling of finite maximum mass.
\end{lemma}
\end{samepage}

Given the flat-continuous family \(b\) in Lemma~\ref{lem:fill}, we seek
a mass-continuous \(H\) with \(\partial H=b\). For each \(x\in X\),
the possible values of \(H(x)\) form the set
\[
 \mathcal P(x):=\{S\in\R_k(V;\mathbb{Z}_2):\partial S=b(x)\}.
\]
First suppose that \(\sup_{x\in X}\F_V(b(x))\) is sufficiently small.
Lemma~\ref{lem:sm-cap}, with constant \(c_V\), gives a chain in each
\(\mathcal P(x)\) of mass at most \(c_V\F_V(b(x))\). For \(x,y\in X\),
applying the same lemma to \(b(y)-b(x)\) gives a chain \(A\) with
\[
 \partial A=b(y)-b(x),\qquad \Mass(A)\leq c_V\F_V(b(y)-b(x)).
\]
Thus any \(S\in\mathcal P(x)\) gives a filling \(S+A\in\mathcal P(y)\)
whose mass distance from \(S\) tends to zero as \(y\to x\).

For \(S\in\mathcal P(x)\) we have \(\mathcal P(x)=S+\Z_k(V;\mathbb{Z}_2)\).
Lemma~\ref{lem:interp} supplies the compatible cellwise interpolation
used in Lemma~\ref{lem:massLC} to extend families of cycles of small mass
diameter from spheres to balls. When \(V\) has boundary, we interpolate on
its smooth double. Translation by \(S\) gives the same diameter bound in
every \(\mathcal P(x)\).
The selection theorem then approximates the zero map by a mass-continuous
\(H\) with \(H(x)\in\mathcal P(x)\) and \(\sup_{x\in X}\Mass(H(x))<\varepsilon\).

For the second assertion, take a flat homotopy \(b_t\) from \(b_0=b\) to
\(b_1=0\). Choose \(0=t_0<\cdots<t_N=1\) so that each difference
\(b_{t_j}-b_{t_{j+1}}\) is uniformly small in flat norm. The first
assertion gives a mass-continuous filling \(H_j\) of each difference.
Their finite sum is mass-continuous and fills \(b\), since
\[
 H(x):=\sum_{j=0}^{N-1}H_j(x),\qquad
 \partial H(x)=\sum_{j=0}^{N-1}\bigl(b_{t_j}(x)-b_{t_{j+1}}(x)\bigr)=b(x).
\]

\begin{lemma}\label{lem:interp}
Let \(V\) be a closed smooth Riemannian manifold and fix \(1\leq k<\dim V\).
For each integer \(m\geq0\) there are \(\delta_m>0\) and
\(C_m<\infty\) with the following property.
Let \(Y\) be a finite cubical complex of dimension \(m\).
Suppose \(Q\) is a degree-\(k\)
chain map on its cells, so that
\[
 Q(\sigma)\in\I_{k+\dim\sigma}(V;\mathbb{Z}_2),\qquad
 \partial Q(\sigma)=Q(\partial\sigma).
\]
Assume that
\(\Mass(Q(\sigma))+\Mass(\partial Q(\sigma))<\delta_m\)
on positive-dimensional cells.
Then the facewise Almgren construction gives a
mass-continuous \(\Phi:Y\to\Z_k(V;\mathbb{Z}_2)\), with
\(\Phi(v)=Q(v)\) at vertices, and, for every
positive-dimensional cell \(\sigma\),
\[
 \operatorname{osc}_{\Mass}(\Phi|_\sigma)
 \leq C_m\max_{\substack{\beta\leq\sigma\\\dim\beta\geq1}}
       \big(\Mass(Q(\beta))+\Mass(\partial Q(\beta))\big).
\]
Fix a triangulation of \(V\) and the associated deformation operators.
Compatible cutting choices made on a subcomplex can be retained when
extending over the remaining cells.
\end{lemma}

\begin{proof}
For \(m=0\) put \(\Phi(v)=Q(v)\). For \(m\geq1\), fix a triangulation
of \(V\) and the deformation operators of Pitts~\cite{Pitts}.
For every edge \(e=[v,w]\), the chain map identity gives
\(Q(w)-Q(v)=\partial Q(e)\). Thus the vertex fineness on a
positive-dimensional cell \(\sigma\) is at most
\(\max_{e\leq\sigma,\,\dim e=1}\Mass(\partial Q(e))\).
For the standard cubes of dimensions \(1,\ldots,m\), let \(\delta_m\) be
the smallest fineness threshold and \(C_m\) the largest oscillation
constant in Lemma~\ref{lem:alm}.

Identify each cell with the standard cube in its varying coordinates
and apply the extension of Liokumovich, Marques, and Neves~\cite{LMN}.
As in Marques and Neves~\cite{MNWillmore}, choose the cutting data first
on the prescribed subcomplex and then on the remaining cells in order
of dimension. The extensions agree on common faces because they use
the same data there. Estimate~\eqref{eq:alm-ext} on \(\sigma\) gives
the asserted bound.
\end{proof}

\begin{lemma}\label{lem:massLC}
Let \(V\) be a compact smooth Riemannian manifold with possibly empty
boundary and fix \(1\leq k<\dim V\).
For each integer \(m\geq1\) there are \(a_m>0\) and \(C_m<\infty\)
such that, for \(0\leq q<m\), every mass-continuous map
\[
 f:S^q\to\Z_k(V;\mathbb{Z}_2),\qquad \sup\Mass(f)\leq a<a_m,
\]
has a mass-continuous extension \(B^{q+1}\to\Z_k(V;\mathbb{Z}_2)\)
of maximum mass at most \(C_ma\). If the image has mass diameter \(a<a_m\), the
extension can be taken to have mass diameter at most \(2C_ma\).
\end{lemma}
\begin{proof}
Suppose first that \(\partial V=\varnothing\). We use the small-mass
contraction of Zhang and Zhu~\cite{ZhangZhu} with the absolute-cycle
extension on \(V\). Write \(I=[0,1]\) and
\(Y=\partial I^{q+1}\) as a cubical model for \(S^q\). If \(a=0\), take the zero extension.
Otherwise sample \(f\) on a subdivision of \(Y\) with cell oscillation
at most \(\nu\leq a\). Give \(Y\times I\) the product grid with the
same mesh in \(I\). Assign those samples to the bottom vertices and zero
to every higher vertex. The mass fineness is
at most \(\nu\) on the bottom and \(2a\) on the cylinder.

For the finitely many \(0\leq q<m\), choose \(2a_m\) below the mass
fineness thresholds in Lemma~\ref{lem:alm} for \(Y\) and \(Y\times I\).
Take \(C\) to be the largest of the corresponding oscillation constants.
On the same cylinder, also consider the vertex data that take the
bottom value \(f(v)\) at every vertex above \(v\). Their fineness is
at most \(\nu\), since vertical edges have equal endpoint values.
By the facewise construction in Lemma~\ref{lem:interp}, the two
extensions agree on the bottom when we make the same choices there.
On the top, comparison with identically zero vertex data gives zero.
Comparing the resulting map
\(J:Y\times I\to\Z_k(V;\mathbb{Z}_2)\) with a vertex in each cell gives
\[
 J(\cdot,1)=0,\qquad \sup_{Y\times I}\Mass(J)\leq(1+2C)a,\qquad
 \sup_Y\Mass\bigl(f-J(\cdot,0)\bigr)\leq(1+C)\nu ,
\]
where \(J\) is mass-continuous. Choose \((1+C)\nu\leq a/2\).
For \(h=f-J(\cdot,0)\), the homotopy
\(h+J(\cdot,t)\) joins \(f\) to \(h\), whose maximum mass is at
most \(a/2\). Iterate on the residual maps and run the \(j\)th homotopy,
starting with \(j=0\), on an interval of length \(2^{-j-1}\).
The mass on interval \(j\) is at most \((2+2C)2^{-j}a\), so setting
the endpoint to zero gives a mass-continuous contraction. This descends
to an extension on the cone on \(Y\).

For the diameter estimate fix \(z\in S^q\), extend \(f-f(z)\) in the
mass ball of radius \(C_ma\) about zero and add \(f(z)\) back.

If \(\partial V\ne\varnothing\), equip the smooth double
\(V\cup_{\partial V}V\) with a smooth Riemannian metric. Let \(\iota\)
be the inclusion of the first copy and let \(r\) map each copy
identically onto \(V\). Both maps are Lipschitz and \(r\circ\iota=\Id_V\).
Apply the closed case to \(\iota_\#\circ f\) and compose the extension
with \(r_\#\). Each pushforward multiplies mass by at most the \(k\)th
power of its Lipschitz constant, so decreasing \(a_m\) and increasing
\(C_m\) gives estimates on \(V\).
\end{proof}

\begin{lemma}\label{lem:sm-cap}
Let \(V\) be a compact smooth Riemannian manifold with possibly empty
boundary and fix \(1\leq k<\dim V\).
There are \(\delta_V>0\) and \(c_V<\infty\) such that
every \(b\in\Zh_{k-1}(V;\mathbb{Z}_2)\) with
\(\F_V(b)<\delta_V\) has a filling \(S\in\R_k(V;\mathbb{Z}_2)\)
with
\begin{equation}\label{eq:sm-cap}
 \partial S=b,\qquad \Mass(S)\leq c_V\F_V(b).
\end{equation}
\end{lemma}
\begin{proof}
For an ordinary cycle, a small flat decomposition
writes \(b=A+\partial B\), where
\(\Mass(A)+\Mass(B)\leq2\F_V(b)\) and \(\partial A=0\).
If \(k>1\), the small-cycle isoperimetric inequality of Federer~\cite{Federer}
fills \(A\) with mass at most
\(C\Mass(A)^{\frac{k}{k-1}}\). When \(\partial V\ne\varnothing\),
apply the inequality on the smooth double of \(V\) and push the filling
forward by the fold onto \(V\). If \(k=1\), requiring
\(\Mass(A)<1\) makes the mod-two zero-chain \(A\) vanish.
Adding the filling of \(A\) to \(B\) gives \eqref{eq:sm-cap} for ordinary cycles.

Reduce the completed-cycle threshold below the
ordinary-cycle threshold. For a nonzero completed cycle,
choose ordinary cycles \(b_j\to b\) with
\(\F_V(b_j-b)\leq2^{-j-3}\F_V(b)\).
Use the ordinary estimate to choose \(S_0\) with \(\partial S_0=b_0\)
and \(S_j\) with \(\partial S_j=b_j-b_{j-1}\) for \(j\geq1\).
The geometric error bound gives
\(\sum_{j\geq0}\Mass(S_j)\leq C\F_V(b)\). Thus \(S:=\sum_j S_j\)
converges in mass, and \eqref{eq:bdry} gives
\(\partial S=\lim_{m\to\infty}\partial\sum_{j=0}^m S_j=\lim_m b_m=b\).
For \(b=0\) take \(S=0\).
\end{proof}

\begin{proof}[Proof of Lemma~\ref{lem:fill}]
Let \(\delta_V,c_V\) be the constants in Lemma~\ref{lem:sm-cap}, and set
\(m=\dim X\). If \(m=0\), then \(X\) is finite and discrete, so
\eqref{eq:sm-cap} applied at each point gives the first assertion for
\(\delta<\delta_V\) with \(c_V\delta<\varepsilon\). For \(m\geq1\), put
\(\mathcal P(x)=\{S\in\R_k(V;\mathbb{Z}_2):\partial S=b(x)\}\).
Write \(\dist_\Mass(S,\mathcal P(y)):=\inf_{A\in\mathcal P(y)}\Mass(S-A)\).
For \(\delta<\frac{\delta_V}{4}\), Lemma~\ref{lem:sm-cap} and
\eqref{eq:bdry} make each fiber a nonempty closed
translate of \(\Z_k(V;\mathbb{Z}_2)\). Adding a filling of \(b(y)-b(x)\) to
\(S\in\mathcal P(x)\) gives
\[
 \dist_\Mass(S,\mathcal P(y))\leq c_V\F_V(b(y)-b(x)),\qquad
 \dist_\Mass(0,\mathcal P(x))\leq c_V\F_V(b(x)).
\]
The first inequality gives lower semicontinuity. By
Lemma~\ref{lem:massLC} the fibers have a common modulus of local
connectivity through dimension \(m-1\). Indeed, a sphere of
diameter less than
\(\rho(t)=\frac{a_m t}{4C_m(a_m+t)}\) extends in the same fiber with
diameter less than \(t\), after increasing \(C_m\) to cover the
diameter estimate.

The map \mbox{\(S\mapsto(\Mass(S-T)-\Mass(T))_T\)} embeds
\(\R_k(V;\mathbb{Z}_2)\) isometrically as a closed subset of
\(\ell^\infty(\R_k(V;\mathbb{Z}_2))\).
Apply the selection theorem of Michael~\cite{Michael} in the uniform
form of Repov\v{s} and Semenov~\cite{RepovsSemenov}. For the closed
fibers above, with common connectivity modulus \(\rho\) and
\(\dim X=m\), it gives \(\sigma=\sigma(m,\rho,\varepsilon)>0\) with the
following implication. If \(\sup_x\dist_\Mass(0,\mathcal P(x))<\sigma\),
the constant zero map admits a continuous approximation \(H\) with
\(H(x)\in\mathcal P(x)\) and \(\sup_x\Mass(H(x))<\varepsilon\).
Choose \(c_V\delta<\sigma\). The second distance estimate verifies the
hypothesis, and membership in the fiber gives \(\partial H(x)=b(x)\).

For the second assertion, take \(\delta\) from the first with
\(\varepsilon=1\). Let \(b_t\) be a flat homotopy from \(b_0=b\) to
\(b_1=0\). By compactness of \(X\times[0,1]\), choose a subdivision
\(0=t_0<\cdots<t_N=1\) so that
\(\sup_x\F_V(b_{t_j}(x)-b_{t_{j+1}}(x))<\delta\) for every \(j\).
For \(0\leq j<N\), let \(H_j\) fill \(b_{t_j}-b_{t_{j+1}}\) by the
first assertion. Then \(H:=\sum_{j=0}^{N-1}H_j\) is mass-continuous,
\(\partial H=b_{t_0}-b_{t_N}=b\), and \(\sup_x\Mass(H(x))\leq N\).
\end{proof}

\subsection{Gluing the pieces}\label{sub:glue}

For \(1\)-cycles, Guth and Liokumovich~\cite{GL} and Staffa~\cite{Staffa} glue neighboring chambers by filling the difference of
their boundary families on the common interface. Here we fill the sum
of all traces in a neighborhood of the faces.

\begin{lemma}\label{prop:close}
Suppose a closed connected Riemannian manifold \((\M^n,g)\) is the union
of \(N\) compact bi-Lipschitz \(n\)-balls \(\overline U_i\) with pairwise
disjoint interiors \(U_i\). Set \(\Sigma=\bigcup_i\partial U_i\).
Choose a compact smooth domain \(V\subset\M\) with the induced metric
such that \(\Sigma\) lies in its interior and \(\M\setminus V\) consists
of one open \(n\)-ball compactly contained in each \(U_i\).
Let \(q_i:\M\to S^n\) be degree-one local collapses
supported in these balls.

Let \(X\) be a finite cubical complex. Suppose the maps
\(\Phi_i:X\to\mathcal C_k(\overline U_i;\mathbb{Z}_2)\) are mass-continuous
and there is a class \(a\in H^{n-k}(X;\mathbb{Z}_2)\) such that
\[
 \sup_{x\in X}\sum_i\Mass(\Phi_i(x))\leq L,\qquad
 (q_{i\#}\circ\Phi_i)^*u=a\quad (1\leq i\leq N).
\]
There is a mass-continuous \(\Phi:X\to\Z_k(\M;\mathbb{Z}_2)_0\) with
\[
 \Phi^*\lambda_{\M,k}=a,\qquad
 \sup_x\|\Phi(x)\|(\M\setminus V)\leq L,\qquad
 \sup_x\Mass(\Phi(x))<\infty .
\]
If the chambers are the top-dimensional simplices of
a smooth triangulation, the domain \(V\) can be chosen
inside any prescribed neighborhood of \(\Sigma\).
\end{lemma}

\begin{proof}
\emph{Step 1. Show that the sum of the traces is nullhomotopic.}
For \(x\in X\) and \(1\leq i\leq N\), let
\(b_i(x):=\tr_{U_i}(\Phi_i(x))\) be the boundary trace in \eqref{eq:trace}.
Lemma~\ref{lem:trace} gives a flat-continuous family \(b_i\) on
\(\partial U_i\). With \(j_i:\partial U_i\hookrightarrow V\) the
inclusions, set
\[
 b(x):=\sum_{i=1}^N j_{i\#}b_i(x)\in\Zh_{k-1}(V;\mathbb{Z}_2)_0 .
\]
We show that \(b\) is nullhomotopic.
Let \(\mathcal G\) be the reduced free topological mod-two group
on the based sphere \(S^{n-k}\). Its elements are finite sums
\(\sum_j[z_j]\) of points, with pairs of equal points cancelling and
the base point equal to zero. It carries the compactly generated
quotient topology from the finite products of the sphere. For this
symmetric product with coefficients of Dold and Thom~\cite{DoldThom},
McCord~\cite{McCord} identifies the topological group
\(\mathcal G=B(\mathbb{Z}_2,S^{n-k})\) as a \(K(\mathbb{Z}_2,n-k)\).
Choose \(f:X\to\mathcal G\)
representing \(a\). For each \(i\), let
\[
 f_i:S^{n-k}\longrightarrow\Z_{k-1}(\partial U_i;\mathbb{Z}_2)_0
\]
be a based representative of \([\partial U_i]\) under Almgren's isomorphism.
Extend \(f_i\) by addition to the map
\[
 \bar f_i:\mathcal G\longrightarrow\Zh_{k-1}(\partial U_i;\mathbb{Z}_2)_0,
 \qquad \bar f_i\Bigl(\sum_j[z_j]\Bigr):=\sum_j f_i(z_j).
\]
Addition is continuous and respects the defining identifications.
Since its restriction to the generating sphere is \(f_i\), this map
induces an isomorphism on \(\pi_{n-k}\).
Both spaces are connected and have trivial homotopy groups in every
other positive degree. Thus \(\bar f_i\) is a weak equivalence.
Since the cells of \(X\) give it a CW structure, \(\bar f_i\) induces a bijection
on homotopy classes of maps from \(X\). The representability theorem
in Hatcher~\cite{Hatcher} identifies these classes with
\(H^{n-k}(X;\mathbb{Z}_2)\). Lemma~\ref{lem:tr-cl}
therefore gives \(b_i\simeq\bar f_i\circ f\).

Let \([\overline U_i]\) denote the mod-two fundamental chain of \(\overline U_i\).
Regarding the chamber chains as currents in \(\M\), we have
\[
 \sum_i[\overline U_i]=[\M],\qquad \sum_i\partial[\overline U_i]=0 .
\]
Each boundary in the second identity is supported in \(V\). Hence
\(\sum_i j_{i*}[\partial U_i]=0\) in \(H_{n-1}(V;\mathbb{Z}_2)\).
By naturality of Almgren's isomorphism, the based sphere map
\(\sum_i j_{i\#}f_i\) is nullhomotopic in \(\Z_{k-1}(V;\mathbb{Z}_2)_0\).

Let \(h(z,t)\) be such a based homotopy from \(\sum_i j_{i\#}f_i\)
to zero. The formula
\[
 \bar h\bigl(\textstyle\sum_j[z_j],t\bigr):=\sum_j h(z_j,t)
\]
descends continuously from each finite product for the same reason.
Its endpoints are \(\sum_i j_{i\#}\bar f_i\) and zero. Composing with
\(f\) and using \(b_i\simeq\bar f_i\circ f\) proves \(b\simeq0\).

\smallskip
\noindent\emph{Step 2. Fill the traces and recover the detecting class.}
Apply Lemma~\ref{lem:fill} to \(b\) on \(V\). It gives a
mass-continuous family \(H:X\to\R_k(V;\mathbb{Z}_2)\) of
finite maximum mass with \(\partial H(x)=b(x)\) for \(x\in X\).
Regard all chains as chains in \(\M\) and set \(F(x):=\sum_i\Phi_i(x)-H(x)\).
This family is mass-continuous. By Lemma~\ref{lem:trace},
\[
 \partial F(x)=\sum_i\partial\bigl(\Phi_i(x)\bigr)-\partial H(x)=b(x)-b(x)=0 .
\]
Excision gives
\(H_k(\M,V;\mathbb{Z}_2)=0\) for \(k<n\), since the complementary components
are balls. Hence \(H_k(V;\mathbb{Z}_2)\to H_k(\M;\mathbb{Z}_2)\) is onto. On each
component \(Y\) of \(X\), fix \(x_Y\in Y\) and take a cycle \(P_Y\) in
\(V\) representing \([F(x_Y)]\) in \(\M\). Since \(F\) is flat-continuous,
\([F(x)]=[F(x_Y)]\) for \(x\in Y\). Put \(\Phi(x):=F(x)-P_Y\) on \(Y\). This family
takes values in \(\Z_k(\M;\mathbb{Z}_2)_0\) and has bounded mass by compactness.
As \(q_i\) is constant on \(V\) and on every \(\overline U_j\) with \(j\ne i\),
\[
 q_{i\#}\circ\Phi=q_{i\#}\circ\Phi_i,\qquad
 \|\Phi(x)\|(\M\setminus V)\leq\sum_i\Mass(\Phi_i(x)).
\]
The first identity gives \(\Phi^*\lambda_{\M,k}=a\).

For a triangulation, exhaust the interior of each reference simplex
by smooth balls with compact closure, by shrinking the simplex and
rounding its corners. Choose one such ball in each chamber containing
the compact part outside the prescribed neighborhood of \(\Sigma\).
The complement of their open interiors is the required smooth
domain \(V\).
\end{proof}

\begin{proof}[Proof of Proposition~\ref{prop:glue}]
For the chosen \(p\)-sweepout \(\Phi_{\Omega_\rho,p}\), set
\[
 a_p:=\Phi_{\Omega_\rho,p}^*\lambda_{\Omega_\rho,k},
 \qquad 0\ne a_p^p\in H^{(n-k)p}(X_p;\mathbb{Z}_2).
\]
For \(x\in X_p\), restrict the canonical representative of
\(\Phi_{\Omega_\rho,p}(x)\) to each open simplex \(E_i\) and set
\[
 \Phi_{i,p}(x):=F_{i\#}\bigl(\Phi_{\Omega_\rho,p}(x)\res E_i\bigr).
\]
The boundary of \(\Phi_{i,p}(x)\) vanishes in \(U_i\), and
\(\|\Phi_{i,p}(x)\|(\partial U_i)=0\), so \(\Phi_{i,p}(x)\in
\mathcal C_k(\overline U_i;\mathbb{Z}_2)\). Restriction to the fixed
set \(E_i\) gives the mass-continuity estimate
\[
 \Mass(\Phi_{i,p}(x)-\Phi_{i,p}(y))
 \leq(1+\alpha)^k\|\Phi_{\Omega_\rho,p}(x)-\Phi_{\Omega_\rho,p}(y)\|(E_i).
\]
Since the \(E_i\) are disjoint,
the Lipschitz bounds for the maps \(F_i\) give
\[
 \sum_i\Mass(\Phi_{i,p}(x))
 \leq (1+\alpha)^k\Mass(\Phi_{\Omega_\rho,p}(x))\leq L_p ,
\]
where the last inequality uses \eqref{eq:e-mass}.
Choose the domain \(V\) of Lemma~\ref{prop:close} inside
\(K_{\varrho_0}\).
Given a collapse \(q_i\) supported
in \(U_i\setminus V\), extend \(q_i\circ F_i\) from \(E_i\) to
\(\Omega_\rho\) by the same constant outside \(E_i\). Denote this
collapse by \(\bar q_i\). Since \(k>0\),
\[
 q_{i\#}\circ\Phi_{i,p}=\bar q_{i\#}\circ\Phi_{\Omega_\rho,p},\qquad
 (q_{i\#}\circ\Phi_{i,p})^*u=\Phi_{\Omega_\rho,p}^*\lambda_{\Omega_\rho,k}=a_p .
\]
Lemma~\ref{prop:close} now gives a mass-continuous family
\(\Phi_p:X_p\to\Z_k(\M;\mathbb{Z}_2)_0\) with
\(\Phi_p^*\lambda_{\M,k}=a_p\), proving \eqref{eq:pull}.
Since \(a_p^p\ne0\), this family is a \(p\)-sweepout. The lemma bounds
its mass outside \(V\) by \(L_p\).
The exterior estimate \eqref{eq:transf} follows from
\(\M\setminus K_{\varrho_0}\subset\M\setminus V\).
\end{proof}

\section{Reducing mass near the simplex faces}\label{sec:reduce}

Estimate~\eqref{eq:transf} controls the mass of the glued sweepout
outside a neighborhood of the simplex faces. Its mass near the faces depends
on the choice of filling. The following proposition bounds the total
mass after a flat homotopy.

Throughout this section fix \(1\leq k<n\). Let \(\Sigma\) be a finite
piecewise smooth hypersurface complex in a closed Riemannian manifold
\((\M^n,g)\). As in Section~\ref{sec:gluing},
write \(K_{\varrho}\) for the closed \(\varrho\)-neighborhood of \(\Sigma\)
and fix \(\varrho_{\max}>0\) below the convexity radius of \((\M,g)\).

\begin{proposition}\label{thm:reduce}
Let \(1\leq k<n\) and \(0<\eta<1\). There is a constant
\(C_\eta<\infty\), depending only on \(\M,\Sigma,k,\eta\), with the
following property. Let \(X\) be a finite cubical complex of dimension
\(m\geq1\). For \(0<\varrho<\varrho_{\max}/4\) and
\(L\geq0\), suppose \(\Phi:X\to\Z_k(\M;\mathbb{Z}_2)\) is
mass-continuous and satisfies
\[
 \sup_{x\in X}\|\Phi(x)\|(\M\setminus K_{\varrho})\leq L .
\]
Then \(\Phi\) is flat-homotopic to a mass-continuous family
\(\widetilde{\Phi}\) satisfying
\begin{equation}\label{eq:reduce}
 \sup_{x\in X}\Mass(\widetilde{\Phi}(x))
 \leq (1+\eta)L+C_\eta\bigl(\varrho^{\frac{k}{n}}m^{\frac{n-k}{n}}+m^{\frac{n-k-1}{n-1}}+1\bigr).
\end{equation}
\end{proposition}

For fixed \(\eta\) and \(\varrho\), \eqref{eq:reduce} controls the
maximum mass of \(\widetilde{\Phi}\) by the exterior mass bound \(L\)
and the dimension of \(X\), independently of the mass of \(\Phi(x)\) inside \(K_{\varrho}\).

Suppose \(\sup_X\Mass(\Phi)\leq L+\mu\) with \(\mu\geq0\). For a small
outer radius \(R>0\), Lemma~\ref{lem:iter} replaces \(\Phi\) by a
flat-homotopic family \(\Phi_+\) with exterior mass at most \(L+t\)
on \(\M\setminus K_{\varrho+cR}\). Here \(c\) depends only on the geometry
and \(t>0\) is prescribed. Write \(a_+:=\max\{a,0\}\). For
\(0<\epsilon<1\), the excess
\(\mu_+:=(\sup_X\Mass(\Phi_+)-(L+t))_+\) satisfies
\begin{equation}\label{eq:step}
 \mu_+\leq\epsilon(L+\mu+1)
 +C_\epsilon\bigl(\varrho R^{k-n}+R^{k-n+1}+mR^k\bigr).
\end{equation}
The balls of radius comparable to \(R\) contribute
\(C_\epsilon(\varrho+R)R^{k-n}\). Passing to smaller balls where
the local mass is large contributes at most \(C_\epsilon mR^k\).

In Section~\ref{sec:prep} we confine the variation of the family to
small balls so that nearby parameters admit common cutting spheres.
Using the fillings and the formula for overlaps from Section~\ref{sub:cuts},
we deform the cycles near the faces in Section~\ref{sub:deform}.
Section~\ref{sub:cont} restores mass continuity with an arbitrarily small
increase in the exterior bound. This lets us iterate \eqref{eq:step}
at increasing scales in Section~\ref{sub:iter} to obtain \eqref{eq:reduce}.

\subsection{Localizing the variation in small balls}\label{sec:prep}

Let \(\M\) be closed. Guth and Liokumovich~\cite{GL} localize the
variation of a family on each parameter cell in balls of small total
radius. To choose a common cutting sphere for nearby parameters, we
use the following neighborhood version of localization.

\begin{definition}\label{def:local}
Given \(\delta>0\), a family \(T:X\to\Z_k(\M;\mathbb{Z}_2)\) is called
\emph{locally \(\delta\)-localized} if for each \(x\in X\) there
are a neighborhood \(O\) of \(x\) and finitely many open balls
\(B_j=B_{r_j}(c_j)\) in \(\M\) such that
\[
 \sum_j r_j<\delta,\qquad
 \spt(T(y)-T(x))\subset\bigcup_j B_j\quad (y\in O).
\]
\end{definition}

For a vertex map \(f\), a \emph{carrier} of a cell \(\sigma\) is a union
\(K_\sigma\) of open balls such that
\[
 \bigcup_{u,v\in\sigma_0}\spt(f(u)-f(v))\subset K_\sigma .
\]

\begin{lemma}\label{lem:paste}
Let \(X\) be a finite cubical complex of dimension \(m\). For every
\(e,\delta>0\) there is \(h_0=h_0(m,\M,k,\delta,e)>0\) with the following
property. Let \(f\) map the vertices of a cubical subdivision of \(X\) to
\(\Z_k(\M;\mathbb{Z}_2)\) with flat fineness less than \(h_0\). On a
refinement there is a vertex map \(\phi\) extending \(f\). For each old
cell \(\sigma\) and each refined vertex \(v\in\sigma\), there are a Borel
partition \(\{P_{v,u}:u\in\sigma_0\}\) of \(\M\) and a rectifiable \(k\)-chain
\(R_v\) such that
\begin{equation}\label{eq:pasting}
 \phi(v)=\sum_{u\in\sigma_0}f(u)\res P_{v,u}+R_v,
 \qquad \Mass(R_v)<e.
\end{equation}
For the same \(v,\sigma\), we have \(\F_\M(\phi(v)-f(u))<e\) for every
\(u\in\sigma_0\). The maximum mass satisfies
\[
 \max_v\Mass(\phi(v))\leq\max_u\Mass(f(u))+e.
\]
Every refined cell has a carrier consisting of at most \(N_m\) balls
of total radius less than \(\delta\), where \(N_m\) depends only on \(m\).
\end{lemma}

\begin{proof}
Let \(h\) be the flat fineness of \(f\). The discrete interpolation of
Guth and Liokumovich~\cite{GL} gives the carriers, a mass increase of at
most \(Ch\), and flat distance at most \(Ch\) from every old vertex
value in the same cell. Here \(C\) and the number of subdivisions added
to each old cell depend only on \(m,\M,k,\delta\). We verify
\eqref{eq:pasting} for their interpolation.

At stage \(j\), fix an old \(j\)-cell \(\sigma\). Let \(A\) be the
value at its chosen vertex and \(B_a\) the previously assigned value at
a vertex \(a\) of its subdivided boundary.
Their construction assigns fillings
\(Q_a\in\I_{k+1}(\M;\mathbb{Z}_2)\) satisfying
\[
 \partial Q_a=B_a-A,
 \qquad
 \Mass(Q_a)\leq C(m,\M,k,\delta)h.
\]
Take the simultaneous coarea covering \(B'_1,\ldots,B'_N\) for these
fillings. The cutting spheres can also be chosen to have zero mass
for every \(Q_a\) and \(B_a\). Set
\(U_i:=B'_i\setminus\bigcup_{h<i}B'_h\), and choose \(a_i\) minimizing
\(\|B_a\|(U_i)\) over the boundary vertices. For a boundary vertex
\(a\) and an integer \(0\leq\ell\leq N\), set
\[
 s(i):=\begin{cases}a,&i\leq\ell,\\a_i,&i>\ell.\end{cases}
 \qquad Q':=\sum_{i=1}^N Q_{s(i)}\res U_i .
\]
The interpolation assigns to each refined vertex \(v\) a value
\(\phi(v)=A+\partial Q'\) of this form. At \(\ell=N\) it gives \(B_a\).
As \(\ell\) decreases by one, the filling on \(U_\ell\) changes from
\(Q_a\) to \(Q_{a_\ell}\). At \(\ell=0\) the value is independent of \(a\).
For the choice at \(v\), denote \(s\) by \(s_v\) and set
\[
 S_v:=\sum_i\bigl(\partial(Q_{s_v(i)}\res U_i)
                    -(\partial Q_{s_v(i)})\res U_i\bigr).
\]
Since the \(U_i\) partition \(\M\), we have
\(\sum_i A\res U_i=A\). Using \(\partial Q_a=B_a-A\) and the simultaneous
coarea estimate of Guth and Liokumovich~\cite{GL}, we obtain
\[
 \phi(v)=\sum_i B_{s_v(i)}\res U_i+S_v,\qquad
 \Mass(S_v)\leq C_j(m,\M,k,\delta)h .
\]

At an original vertex \(v\), take \(P_{v,v}=\M\), the other pieces
empty, and \(R_v=0\). Suppose that each preceding value has already been
written as
\[
 B_a=\sum_{u\in\sigma_0}f(u)\res P_{a,u}+R_a.
\]
Here \(P_{a,u}=\varnothing\) for vertices \(u\) outside the old face
containing \(a\) on which \(B_a\) was assigned. Substitution gives
\[
 P_{v,u}:=\bigcup_i\bigl(U_i\cap P_{s_v(i),u}\bigr),\qquad
 R_v:=S_v+\sum_iR_{s_v(i)}\res U_i .
\]
The \(P_{v,u}\) are disjoint and cover \(\M\) because the \(U_i\)
partition \(\M\) and the \(P_{s_v(i),u}\) partition each \(U_i\) after
restriction. There are at most \(2^m\) vertices in \(\sigma_0\).
Let \(\eta_j\) be the largest residual mass through stage \(j\).
The coarea coverings use at most \(N=N(m,\M,k,\delta)\) balls per cell, so
\[
 \eta_0=0,\qquad \eta_j\leq N\eta_{j-1}+C_j(m,\M,k,\delta)h .
\]
There are at most \(m\) stages. Thus \(\eta_m\leq C'h\) with
\(C'=C'(m,\M,k,\delta)\). Taking \(h_0\) below the interpolation
threshold and with \(\max\{C,C'\}h_0<e\) gives the stated estimates.
\end{proof}

In Lemma~\ref{lem:paste}, take \(f\) to be the restriction of a family
\(\Phi:X\to\Z_k(\M;\mathbb{Z}_2)\) to the old vertices.
Suppose \(\operatorname{osc}_{\Mass}(\Phi|_\sigma)\leq\nu\) on each old
cell \(\sigma\). For a refined vertex \(v\) and a parameter \(x\) in the same old
cell \(\sigma\), \eqref{eq:pasting} gives
\begin{equation}\label{eq:v-mass}
 \Mass(\phi(v)-\Phi(x))
 \leq\sum_{u\in\sigma_0}\Mass\bigl((\Phi(u)-\Phi(x))\res P_{v,u}\bigr)+e
 \leq 2^m\nu+e .
\end{equation}

\begin{proposition}\label{prop:prep}
Let \(X\) be a finite cubical complex of dimension \(m\). Fix a
mass-continuous map \(\Phi:X\to\Z_k(\M;\mathbb{Z}_2)\). Given \(\delta,\zeta>0\),
there exist a flat-continuous, locally \(\delta\)-localized family \(T:X\to\Z_k(\M;\mathbb{Z}_2)\)
flat-homotopic to \(\Phi\) and a family of finite positive measures
\(V_x\) on \(\M\) that is \emph{weakly continuous}, meaning that
\(x\mapsto\int_\M\psi\,dV_x\) is continuous for every continuous
\(\psi:\M\to\mathbb R\), with the following properties.
For each \(x\in X\) there is a positive measure \(E_x\) such that
\begin{equation}\label{eq:control}
 \Mass(T(x)-\Phi(x))<\zeta,\qquad
 \|T(x)\|\leq V_x\leq\|\Phi(x)\|+E_x,\qquad E_x(\M)<\zeta .
\end{equation}
Moreover,
\[
 \lim_{\rho\downarrow0}\sup_{x\in X,\ z\in \M}V_x(B_\rho(z))=0 .
\]
In particular, \(T\) has no concentration of mass.
\end{proposition}

\begin{proof}
\emph{Step 1. Extend the vertex values in nested balls.}
Let \(\delta_0\) be an initial localization scale, and let \(\nu,e>0\).
Subdivide \(X\) until \(\Phi\) has mass oscillation less than \(\nu\) on each
cell and its flat fineness meets the threshold of
Lemma~\ref{lem:paste} for \(\delta_0,e\). Denote the refined
vertex map by \(\phi\) and set \(\rho=2^m\nu+e\). By
\eqref{eq:v-mass}, if \(v\) is a refined vertex of an
old cell \(\sigma\), then \(\Mass(\phi(v)-\Phi(x))\leq\rho\) for
every \(x\in\sigma\).

Guth and Liokumovich~\cite{GL} extend a localized family cell by cell
using radial contractions in nested carriers. We use the version of
Staffa~\cite{Staffa} that contracts differences from a fixed vertex
value. Starting with no balls on vertices, in each positive-dimensional
cell \(\sigma\) combine its carrier balls with those
already constructed on its facets. Enlarge the balls slightly, at most
doubling their total radius, and merge any pair with intersecting closures.
Two such balls of radii \(a,b\) fit in a ball of radius \(a+b\) whose
center lies on a minimizing geodesic between their centers. Repeating
this gives balls \(U_{\sigma,i}\) with disjoint closures. Each closed
facet ball lies in one of the open \(U_{\sigma,i}\). If \(D_j\delta_0\)
bounds the total radius in dimension \(j\), we may take \(D_0=0\) and
\(D_j=2(1+2jD_{j-1})\), since a \(j\)-cube has \(2j\) facets. Choose
\(\delta_0\) so that \(D_m\delta_0<\delta\) and all the balls lie within
the convexity scale used below.

On each refined cell \(\sigma\), choose a vertex \(v_\sigma\) and set
\(A_\sigma:=\phi(v_\sigma)\). Put \(F(v):=\phi(v)\) on vertices.
For \(\dim\sigma>0\), let \(b_\sigma\) be its barycenter. Every
\(x\ne b_\sigma\) in \(\sigma\) has a unique expression
\(x=(1-s)b_\sigma+sy\) with \(y\in\partial\sigma\) and \(0<s\leq1\).
For each carrier ball \(U=B_r(c)\), define
\(P_{U,s}(z):=\exp_c(s\exp_c^{-1}(z))\) on \(U\). Once \(F\) is
defined on \(\partial\sigma\), set \(F(b_\sigma):=A_\sigma\) and
\begin{equation}\label{eq:cone}
 F(x):=A_\sigma+\sum_i(P_{U_{\sigma,i},s})_\#
           \bigl((F(y)-A_\sigma)\res U_{\sigma,i}\bigr).
\end{equation}
If \(y\) lies in a face \(\tau\), then \(F(y)-A_\tau\) is supported
in the face carrier by induction, and \(A_\tau-A_\sigma\) is a
difference of vertex values in \(\sigma\). Their sum has compact
support in the union of the disjoint parent balls. Hence its
restriction to each ball is a closed normal cycle.
At \(s=1\), the formula is the prescribed boundary
family. At \(s=0\), all contracted terms vanish
because \(k>0\), and the value is \(A_\sigma\).

For \(\rho_c(z):=\tfrac12\dist_g(c,z)^2\), the convexity
scale can be chosen so that
\(\operatorname{Hess}\rho_c\geq\tfrac12g\).
Radial contraction by the factor \(s\) is the negative
gradient flow of \(\rho_c\) for time \(-\log s\).
For the differential \(Y(t)\) of the flow applied to a tangent vector,
\[
 \frac{d}{dt}|Y|^2=-2\operatorname{Hess}\rho_c(Y,Y)\leq-|Y|^2.
\]
At \(t=-\log s\) this yields
\(\|dP_{U,s}\|\leq s^{1/2}\) for \(s>0\). Since \(P_{U,0}\) is constant,
\begin{equation}\label{eq:rad-Jac}
 J_kP_{U,s}\leq s^{k/2}\leq1\qquad(0\leq s\leq1).
\end{equation}

\smallskip
\noindent\emph{Step 2. Bound the mass on each flag simplex.}
Use the barycentric subdivision of the refined cells. A maximal flag
\(\mathfrak f=(\tau_0<\cdots<\tau_q)\), starting at a vertex, gives the
closed simplex with vertices the barycenters of the \(\tau_j\). For
\(x\) in this simplex with barycentric coordinates
\((\lambda_0,\ldots,\lambda_q)\), put \(S_j:=\sum_{h=0}^j\lambda_h\).
The radial parameter at level \(j\geq1\) is \(s_j:=S_{j-1}/S_j\) if
\(S_j>0\). Set \(s_j=1\) when \(S_j=0\). Then
\(\prod_{\ell=j}^q s_\ell=S_{j-1}\).

For \(1\leq j\leq q\) and each carrier ball \(U_{j,i}\) of \(\tau_j\),
define the fixed cycle
\[
 C_{j,i}:=(A_{\tau_{j-1}}-A_{\tau_j})\res U_{j,i}.
\]
For \(\ell=j,\ldots,q\), let \(i_\ell\) be the unique index for which
\(U_{j,i}\subseteq U_{\ell,i_\ell}\), with \(i_j=i\). Define on \(U_{j,i}\)
\[
 H_{j,i,x}:=P_{U_{q,i_q},s_q}\circ\cdots\circ P_{U_{j,i_j},s_j}.
\]
Each radial map sends its ball into itself. Substituting \eqref{eq:cone}
in order along the flag gives
\[
 F(x)=A_{\tau_q}+\sum_{j=1}^q\sum_i(H_{j,i,x})_\# C_{j,i}.
\]
All the chosen vertices belong to a common old cell. By \eqref{eq:v-mass}
and the disjointness of the balls at each level,
\begin{equation}\label{eq:atom}
 \sum_{j,i}\Mass(C_{j,i})\leq
 \sum_{j=1}^q\Mass(A_{\tau_{j-1}}-A_{\tau_j})\leq 2m\rho .
\end{equation}
Thus \(\Mass(F(x)-\Phi(x))\leq(2m+1)\rho\).

On this flag simplex define
\[
 W_{\mathfrak f,x}:=\|A_{\tau_q}\|+
   \sum_{j,i} S_{j-1}^{k/2}(H_{j,i,x})_\#\|C_{j,i}\|.
\]
Here the pushforward is that of a measure. For each Borel set \(B\),
the area formula and \eqref{eq:rad-Jac} give
\[
 \|(H_{j,i,x})_\#C_{j,i}\|(B)
 \leq S_{j-1}^{k/2}\|C_{j,i}\|(H_{j,i,x}^{-1}(B)).
\]
Hence \(W_{\mathfrak f,x}\geq\|F(x)\|\), and its mass in excess of
\(\|A_{\tau_q}\|\) is at most \(2m\rho\). Where \(S_{j-1}>0\), every
map in the composition varies continuously with \(x\). As
\(S_{j-1}\to0\), the corresponding measure has total mass at most
\(S_{j-1}^{k/2}\Mass(C_{j,i})\to0\), irrespective of the choices
at zero denominators. Thus \(W_{\mathfrak f,x}\) is weakly continuous
on the closed flag simplex. For flat continuity, interpolate each radial
factor linearly from \(s_\ell(x)\) to \(s_\ell(x')\). Its spatial
differential has norm at most one, and its speed is at most
\(\delta|s_\ell(x)-s_\ell(x')|\) since the ball has radius less than \(\delta\).
The homotopy formula for the cycle \(C_{j,i}\) gives
\[
 \F_\M\bigl((H_{j,i,x})_\# C_{j,i}-(H_{j,i,x'})_\# C_{j,i}\bigr)
 \leq \delta\Mass(C_{j,i})\sum_{\ell=j}^q |s_\ell(x)-s_\ell(x')| .
\]
Where \(S_{j-1}>0\) all these factors are continuous. Where \(S_{j-1}=0\),
the mass bound \(S_{j-1}^{k/2}\Mass(C_{j,i})\) gives continuity instead.
Thus \(F\) is flat-continuous on each closed flag simplex and hence on \(X\).

\smallskip
\noindent\emph{Step 3. Combine the measures on adjacent simplices.}
The measures on adjacent flag simplices can differ on their common
face. We first modify the parameter map.
On the flag triangulation choose
\(0<t<\frac{1}{m+1}\). Let \(\lambda_i(x)\) denote the coordinate at vertex
\(i\), extended by zero off its star. Define
\[
 R_i(x)=
 \frac{(\lambda_i(x)-t)_+}
      {\sum_j(\lambda_j(x)-t)_+}.
\]
The denominator is positive because a simplex has
at most \(m+1\) vertices.
Let \(R(x)\) be the point with barycentric coordinates \(R_i(x)\).
The homotopy \((1-s)x+sR(x)\) stays in the simplex containing \(x\).
For fixed \(x\), the set
\(\bigcap_{i:\lambda_i(x)=0}\{y:\lambda_i(y)<t\}\) is a neighborhood
of \(x\). On it \(R_i(y)=0\) whenever \(\lambda_i(x)=0\), so its image
lies in the smallest face containing \(x\).

Take a finite open cover \(O_a\) with \(R(O_a)\) contained in a
closed simplex of a flag \(\mathfrak f_a\). Let \(A_a\) be the chosen
vertex value of the largest cell in that flag. Choose a subordinate partition
of unity \(\chi_a\) with \(\spt\chi_a\subset O_a\), and put
\[
 T(x):=F(R(x)),\qquad V_x:=\sum_{a:\chi_a(x)>0}\chi_a(x)W_{\mathfrak f_a,R(x)} .
\]
Since \(\spt\chi_a\subset O_a\), the weighted measure extends
weakly continuously by zero off \(O_a\). For \(x,y\in O_a\), both
\(T(x)-A_a\) and \(T(y)-A_a\) have support in the carrier of the largest
cell of \(\mathfrak f_a\). Hence \(\spt(T(y)-T(x))\) lies in the same
balls of total radius less than \(\delta\), as required by
Definition~\ref{def:local}. Each \(W_{\mathfrak f_a,R(x)}\) dominates
\(\|T(x)\|\) on \(O_a\), and \eqref{eq:atom} bounds
\((W_{\mathfrak f_a,R(x)}-\|A_a\|)(\M)\) by \(2m\rho\). Moreover
\[
 \|A_a\|\leq\|\Phi(x)\|+\|A_a-\Phi(x)\|,\qquad
 \Mass(A_a-\Phi(x))\leq\rho+\nu .
\]
Indeed \(R(x)\) and \(x\) belong to a common old cell, and
\(A_a\) is within \(\rho\) of \(\Phi(R(x))\). In \eqref{eq:control} take
\[
 E_x:=\sum_{a:\chi_a(x)>0}\chi_a(x)
 \bigl(\|A_a-\Phi(x)\|+W_{\mathfrak f_a,R(x)}-\|A_a\|\bigr).
\]
Each summand is a positive measure, and \(E_x(\M)\leq(2m+1)\rho+\nu\).
The same bound holds for \(\Mass(T(x)-\Phi(x))\). Let \(\gamma_X>0\)
be the threshold of Guth and Liokumovich~\cite{GL} for flat homotopy
of bounded-mass, flat-continuous maps on \(X\). Choose \(e,\nu\) so that
\[
 (2m+1)(2^m\nu+e)+\nu<\min\{\zeta,\gamma_X\}.
\]

Each measure \(V_x\) is nonatomic.
The fixed mass measures are positive-dimensional
rectifiable measures. A term with a vanishing weight
is zero. Every remaining radial composition is
injective on its domain, so its pushforward of a
nonatomic measure is nonatomic.
A weakly continuous family of nonatomic measures
on compact parameter and spatial spaces has uniform
no concentration. Indeed, otherwise sequences
\(x_j\to x\), \(z_j\to z\), and \(r_j\downarrow0\)
would satisfy
\(V_{x_j}(B_{r_j}(z_j))\geq c>0\).
For each fixed \(r>0\), these balls eventually lie
in \(\overline B_r(z)\). The closed-set inequality
for weak convergence then gives
\(V_x(\overline B_r(z))\geq c\).
Letting \(r\downarrow0\) contradicts nonatomicity.
Domination gives \eqref{eq:no-conc} for \(T\). Both \(T\) and \(\Phi\)
have bounded mass, and \(\sup_x\F_\M(T(x)-\Phi(x))<\gamma_X\) by
the mass difference estimate. Hence they are flat-homotopic.
\end{proof}

\subsection{Cuts and fillings in overlapping balls}\label{sub:cuts}

To replace a piece cut from a cycle, we need a filling of its boundary
with controlled mass. Where the cutting balls overlap, we must also
fill the boundary of the restriction to each intersection. To count
the balls needed near the faces, we first estimate the volume of \(K_{\varrho}\).
For small \(\varrho>0\), cover the bounded domains of Lipschitz
parametrizations of the faces of \(\Sigma\) by cubes of side \(\varrho\).
Their images lie in at most \(C\varrho^{1-n}\) balls of radius \(C\varrho\).
Concentric balls of radius \((C+1)\varrho\) cover \(K_\varrho\). Each
has volume at most \(C'\varrho^n\), so
\begin{equation}\label{eq:col-vol}
 \Vol(K_{\varrho})\leq C_\Sigma \varrho .
\end{equation}
Compactness gives the same estimate for large \(\varrho\) after increasing
\(C_\Sigma\). All radial contractions below take place within a
fixed convexity scale. Geometric constants may depend on \(\M,\Sigma,k\).

\begin{lemma}\label{lem:cap}
Let \(a=2\). For all sufficiently small \(\rho>0\) and all \(0<\tau<1\),
each normal \((k-1)\)-cycle \(b\) supported in \(B_{3a\rho}(c)\)
has a normal \(k\)-chain \(K\) with
\[
 \partial K=b,\qquad
 \spt K\subset B_{c_1\rho}(c),\qquad
 \Mass(K)\leq\tau\rho\,\Mass(b)+C_\tau\rho^k.
\]
When \(k=1\), assume that \(b\) has augmentation zero in \(\mathbb{Z}_2\).
The support constant \(c_1\) is independent of \(\tau\).
\end{lemma}

\begin{proof}
Use normal coordinates centered at \(c\). At sufficiently small radii,
the chart and its inverse have uniformly bounded Lipschitz constants.
Apply the cubical deformation theorem of Federer and Fleming~\cite{FedererFleming}
in the form proved by White~\cite{White} to the coordinate image of \(b\)
at mesh \(h=c_0\tau\rho\). The averaged homotopy estimate gives a
translated grid, a cellular cycle \(b_h\), and a chain \(H\) such that,
after mapping back to \(\M\),
\[
 b-b_h=\partial H,\qquad
 \Mass(H)\leq Ch\Mass(b)\leq\tau\rho\Mass(b).
\]
Here \(c_0\) is chosen so that \(Cc_0\leq1\). The cubical deformation
moves points by at most \(Ch\), so a grid box of side at most \(C'\rho\)
contains the supports of \(H\) and \(b_h\) in coordinates. The box is
contractible. Thus there is a cellular \(k\)-chain \(K_h\) in the box
with \(\partial K_h=b_h\). For \(k=1\), this uses that
\(b_h=b-\partial H\) has augmentation zero. Each of the at most
\(C(\rho/h)^n\) grid \(k\)-cells occurs with coefficient zero or one.
In \(\M\), each cell has mass at most \(Ch^k\), so
\[
 \Mass(K_h)\leq C(\rho/h)^n h^k\leq C_\tau\rho^k .
\]
Set \(K:=H+K_h\). Then \(\partial K=b\) and its support lies in the
image of the box, inside \(B_{c_1\rho}(c)\) with \(c_1\) independent of \(\tau\).
\end{proof}

In Proposition~\ref{prop:step} we fix an outer scale \(R>0\) and use
a finite set of centers \(\mathcal N_j\subset\M\) at each scale
\(r_j=128^{-j}R\). For \(e=(j,c)\) with \(c\in\mathcal N_j\), each
label \(\ell\) specifies a cutting ball \(B_t(c)\), \(4r_j<t<6r_j\),
valid on an open subset \(O_{e,\ell}\) of the parameter space \(X\).
Guth and Liokumovich~\cite{GL}
bound the number of radial layers in transition by \(\dim X\). We
need to count the choices of scale and cutting radius together.

\begin{lemma}\label{lem:select}
Let \(X\) be a finite cubical complex of dimension \(m\). For an integer
\(J\geq0\), let \(\mathcal N_0,\ldots,\mathcal N_J\) be finite sets.
For every \(e=(j,c)\) with \(c\in\mathcal N_j\), let \(m_e:X\to[0,\infty)\)
be continuous and let \(O_{e,1},\ldots,O_{e,q_e}\) be an open cover of \(X\).
Fix \(\kappa>0\) and \(\kappa=\kappa_0<\cdots<\kappa_{J+1}=2\kappa\).

There are continuous functions \(f_e,w_{e,\ell}:X\to[0,1]\) with
\(\sum_{\ell=1}^{q_e} w_{e,\ell}=1\) and \(\spt w_{e,\ell}\subset O_{e,\ell}\).
For \(e=(j,c)\) and every \(x\in X\),
\begin{equation}\label{eq:selmass}
 m_e(x)\leq\kappa_j\quad\Longrightarrow\quad f_e(x)=0,
 \qquad
 m_e(x)\geq\kappa_{j+1}\quad\Longrightarrow\quad f_e(x)=1.
\end{equation}
At each \(x\in X\),
\begin{equation}\label{eq:sel-dim}
 \#\{e:0<f_e(x)<1\}
 +\sum_e\bigl(\#\{\ell:w_{e,\ell}(x)>0\}-1\bigr)
 \leq m.
\end{equation}
\end{lemma}

\begin{proof}
Choose a simplicial subdivision of \(X\) so fine that, for each \(e=(j,c)\),
every closed vertex star lies in some \(O_{e,\ell}\) and every simplex
\(\sigma\) satisfies
\[
 \max_\sigma m_e-\min_\sigma m_e<\frac{\kappa_{j+1}-\kappa_j}{2}.
\]
At a vertex \(v\), put \(f_e(v)=1\) if
\(m_e(v)>(\kappa_j+\kappa_{j+1})/2\), and \(f_e(v)=0\) otherwise.
Choose \(\ell_e(v)\) with \(\overline{\operatorname{st}}(v)\subset
O_{e,\ell_e(v)}\), and set \(w_{e,\ell}(v)=\mathbf 1_{\{\ell=\ell_e(v)\}}\).

Let \(\Delta^{q_e-1}=\{w\in[0,1]^{q_e}:\sum_\ell w_\ell=1\}\).
The prescribed vertex values give a map
\[
 W(v):=\bigl(f_e(v),(w_{e,\ell}(v))_\ell\bigr)_e
 \ \in\ P:=\prod_e\bigl([0,1]\times\Delta^{q_e-1}\bigr).
\]
For a parameter simplex \(\sigma\), let \(P_\sigma\) be the smallest face
of \(P\) containing \(W(v)\) for every vertex \(v\) of \(\sigma\).
Then \(P_\tau\subseteq P_\sigma\) for each face \(\tau\subseteq\sigma\).
We extend \(W\) so that each \(q\)-simplex \(\sigma\) maps into the
\(q\)-skeleton of \(P_\sigma\). Inductively, cone \(W|_{\partial\sigma}\)
to a point of the convex face \(P_\sigma\). Since the boundary map is
cellular, relative cellular approximation as in Hatcher~\cite{Hatcher}
gives the required extension with the same boundary values.

If \(m_e(x)\leq\kappa_j\) at \(x\in\sigma\), the oscillation bound puts
every vertex value of \(m_e\) below the midpoint, so \(f_e=0\) throughout
\(\sigma\). If \(m_e(x)\geq\kappa_{j+1}\), all vertex values are above
the midpoint and \(f_e=1\) throughout \(\sigma\). This proves
\eqref{eq:selmass}. The support of \(w_{e,\ell}\) lies in the finite
union of the closed stars assigned label \(\ell\) for \(e\), hence in
\(O_{e,\ell}\).

The smallest face of \(P\) containing \(W(x)\) has one interval
dimension for each \(e\) with \(0<f_e(x)<1\) and a simplex factor of
dimension \(\#\{\ell:w_{e,\ell}(x)>0\}-1\) for each \(e\).
The sum in \eqref{eq:sel-dim} is therefore its dimension, at most
\(\dim\sigma\leq m\) for \(x\in\sigma\).
\end{proof}

Fix Borel sets \(U_1,\ldots,U_q\subseteq\M\) and Lipschitz maps
\(P_1,\ldots,P_q:\M\to\M\). We partition \(\M\) according to which
sets contain each point and apply the corresponding maps to each piece of
the original cycle in order. Index sets range over all subsets of
\(\{1,\ldots,q\}\).

Put \(A_i:=P_{i\#}-\Id\). For \(S=\{i_1<\cdots<i_d\}\), define
\[
 \begin{aligned}
 U_S&:=\bigcap_{i\in S}U_i, & E_S&:=U_S\setminus\bigcup_{i\notin S}U_i,\\
 P_S&:=P_{i_d}\circ\cdots\circ P_{i_1}, &
 A_S&:=\prod_{i\in S}^{\leftarrow}A_i=A_{i_d}\cdots A_{i_1}.
 \end{aligned}
\]
The arrow indicates that the factors act in increasing index order, with
\(A_{i_1}\) acting first. Here \(U_\varnothing=\M\) and both empty
compositions are identities.

\begin{lemma}\label{lem:ordrep}
Let \(T\in\Z_k(\M;\mathbb{Z}_2)\) with \(k>0\). For each nonempty \(S\),
suppose \(T\res U_S\) and \(K_S\) are normal \(k\)-chains with
\(\partial K_S=\partial(T\res U_S)\), taking \(K_S=0\) when \(U_S=\varnothing\).
These data define the \(k\)-cycle
\begin{equation}\label{eq:ord-rep}
 Z:=T+\sum_{S\ne\varnothing}A_S(T\res U_S-K_S)
   =\sum_J P_{J\#}(T\res E_J)-\sum_{S\ne\varnothing}A_SK_S .
\end{equation}

For each \(S\ne\varnothing\) with \(U_S\ne\varnothing\), suppose the maps
\(P_i\), \(i\in S\), send a common set \(B_S\supseteq U_S\cup\spt K_S\)
into itself without increasing the mass of rectifiable \(k\)-chains supported there. Then
\[
 \Mass(P_{S\#}(T\res E_S))\leq\|T\|(E_S),\qquad
 \Mass(A_SK_S)\leq 2^{|S|}\Mass(K_S).
\]
If some \(P_i\), \(i\in S\), is constant on \(B_S\), then \(P_{S\#}(T\res E_S)=0\).
\end{lemma}

\begin{proof}
Each \(T\res U_S-K_S\) has zero boundary, and each \(A_i\) commutes with
\(\partial\). Hence \(\partial Z=0\). Since \(U_S\) is the disjoint union
of the \(E_J\) with \(J\supseteq S\), the operator acting on \(T\res E_J\)
in the first expression for \(Z\) is
\begin{equation}\label{eq:bool-id}
 \sum_{S\subseteq J}A_S
 =\prod_{i\in J}^{\leftarrow}(\Id+A_i)=P_{J\#}.
\end{equation}
Indeed, choosing \(A_i\) precisely for \(i\in S\) gives the term \(A_S\)
in the ordered product. Substitution of \eqref{eq:bool-id} gives \eqref{eq:ord-rep}.

The empty index set contributes \(T\res E_\varnothing\).
For \(S\ne\varnothing\) with \(U_S\ne\varnothing\), choose compact \(F_h\subseteq E_S\) with
\(\|T\|(E_S\setminus F_h)\to0\). The successive pushforwards of \(T\res F_h\)
are supported in \(B_S\) and have mass at most \(\|T\|(F_h)\). A factor
constant on \(B_S\) sends the chain to zero since \(k>0\). As \(P_S\)
is Lipschitz, \(P_{S\#}(T\res F_h)\) converges in mass to \(P_{S\#}(T\res E_S)\).
This gives both assertions for \(E_S\). Finally, \(A_SK_S\) expands into
\(2^{|S|}\) terms \(P_{J\#}K_S\), one for each \(J\subseteq S\).
Each has mass at most \(\Mass(K_S)\) because the successive pushforwards
are supported in \(B_S\).
\end{proof}

\subsection{Reducing mass in one step}\label{sub:deform}

On each intersection of cutting balls, the restriction of the original
cycle and the chosen filling have the same boundary. Their difference
is a cycle that we can contract radially. The next proposition combines
these contractions at a prescribed outer scale \(R\) and bounds the
mass of the resulting family.

Let \(X\) be a finite cubical complex of dimension \(m\geq1\) and
\(T:X\to\Z_k(\M;\mathbb{Z}_2)\) a flat-continuous family. Let
\((V_x)_{x\in X}\) be a weakly continuous family of positive measures on \(\M\)
with \(\lim_{h\downarrow0}\sup_{x\in X,\,z\in\M}V_x(B_h(z))=0\).
For \(A,\varrho>0\) and \(L\geq0\), assume
\[
 \|T(x)\|\leq V_x,\qquad V_x(\M)\leq A,\qquad
 \|T(x)\|(\M\setminus K_{\varrho})\leq L \quad (x\in X).
\]

\begin{proposition}\label{prop:step}
There are constants \(c,R_0>0\) depending only on \(\M,\Sigma,k\) and,
for each \(0<\epsilon<1\), a constant \(C_\epsilon>0\) depending only on
\(\M,\Sigma,k,\epsilon\), with the following property.
Fix \(0<R<R_0\). Suppose there are \(\delta>0\) and an integer \(J\geq0\)
such that \(T\) is locally \(\delta\)-localized and the radius \(r_J:=128^{-J}R\) satisfies
\[
 100\delta<r_J,\qquad
 \sup_{x\in X,\,z\in\M}V_x(B_{16r_J}(z))<\frac{\epsilon A}{8m}.
\]
Then a flat homotopy with bounded mass and no concentration of mass joins
\(T\) to a family \(Z:X\to\Z_k(\M;\mathbb{Z}_2)\) satisfying
\begin{align}
 \spt(Z(x)-T(x))&\subset K_{\varrho+cR},
 \label{eq:st-spt}\\
 \sup_x\Mass(Z(x))
 &\leq L+\epsilon A+
 C_\epsilon\big((\varrho+R)R^{k-n}+mR^k\big).
 \label{eq:st-mass}
\end{align}
\end{proposition}

Fix the data of Proposition~\ref{prop:step}. Starting with the cover
of \(K_\varrho\) at successive scales in Lemma~\ref{lem:nets}, we choose
cutting balls in Lemma~\ref{lem:cuts} so that the restriction of \(T(x)\)
to each intersection has the same boundary for nearby parameters.
The original cycle has mass at most \(L\) outside \(K_\varrho\).
Lemma~\ref{lem:active} bounds its mass left uncovered inside \(K_\varrho\),
and Lemma~\ref{lem:fcost} bounds the fillings on overlaps. The radial
homotopy in Lemma~\ref{lem:rhom} combines these estimates.

Put \(a:=2\), \(\theta:=1/128\), \(\kappa:=\epsilon A/(8m)\), and
\(r_j:=\theta^jR\) for \(0\leq j\leq J\). At level \(j\), choose a
maximal \(r_j\)-separated set \(\mathcal N_j\subset\M\). For a node
\(e=(j,c_e)\) with \(c_e\in\mathcal N_j\), write \(r_e:=r_j\).
Level-zero nodes are called roots. Since the closed \(r_{j-1}\)-balls
at level \(j-1\) cover \(\M\), each node \(e\) at level \(j\geq1\)
has a choice of parent \(\pi(e)\) with
\(\dist_g(c_e,c_{\pi(e)})\leq r_{j-1}\). Fix one such parent.

Only centers near \(K_\varrho\) will be used. Put \(H:=7a/2\), fix
\(C_0>H/(1-\theta)\) depending only on \(a,\theta\), and retain the nodes
\[
 \mathcal N'_j:=\{e=(j,c_e):c_e\in\mathcal N_j,\,
                      \dist_g(c_e,K_\varrho)\leq C_0r_j\}.
\]
For each retained \(e\), choose a continuous cutoff \(0\leq\chi_e\leq1\)
equal to one on \(B_{4ar_e}(c_e)\) and zero outside \(B_{8ar_e}(c_e)\).
The function \(m_e(x):=\int_\M\chi_e\,dV_x\) is continuous by weak
continuity of the measures.

\begin{lemma}\label{lem:nets}
Every retained node of positive level has a retained parent. For each \(D>0\), every ball
of radius \(Dr_j\) contains at most \(C(D,\M)\) level-\(j\) centers.
For retained nodes \(e,g\) at levels \(j,j+1\), respectively,
\begin{equation}\label{eq:mono}
 \dist_g(c_e,c_g)\leq Hr_e\quad\Longrightarrow\quad m_e\geq m_g.
\end{equation}
At level \(J\) one has \(m_e<\kappa\). The number of retained roots satisfies
\begin{equation}\label{eq:roots}
 \#\mathcal N'_0\leq CR^{-n}\Vol(K_{\varrho+(C_0+1)R})
                  \leq C(\varrho+R)R^{-n}.
\end{equation}
For every \(z\in K_\varrho\) there are retained nodes \(e_j=(j,c_j)\)
with \(\pi(e_{j+1})=e_j\) such that
\begin{equation}\label{eq:anc-cov}
 \dist_g(z,c_j)\leq r_J+\sum_{h=j}^{J-1}r_h\leq\frac{r_j}{1-\theta}
 \qquad(0\leq j\leq J).
\end{equation}
\end{lemma}

\begin{proof}
Suppose \(g\in\mathcal N'_{j+1}\) and a level-\(j\) center \(c_e\)
lies within \(Hr_j\) of \(c_g\). Then
\[
 \dist_g(c_e,K_\varrho)\leq Hr_j+C_0r_{j+1}<C_0r_j .
\]
This proves that \(e\) is retained, in particular when \(e=\pi(g)\).
The disjoint \(r_j/2\)-balls
about the centers in \(B_{Dr_j}(z)\) lie in \(B_{(D+1/2)r_j}(z)\).
The uniform ball-volume bounds give the asserted count. In particular,
each parent has at most \(C(2/\theta,\M)\) children.

Under the distance condition in \eqref{eq:mono}, the support of \(\chi_g\)
lies in \(B_{4ar_e}(c_e)\) because \(H+8a\theta<4a\). Hence
\(\chi_e\geq\chi_g\), giving \eqref{eq:mono}. At level \(J\) the cutoff
vanishes off \(B_{16r_J}(c_e)\), whose \(V_x\)-mass is less than \(\kappa\).
The \(R/2\)-balls about the retained roots are disjoint and lie in
\(K_{\varrho+(C_0+1)R}\). Their volume lower bound and
\eqref{eq:col-vol} give \eqref{eq:roots}.

Choose a level-\(J\) center within \(r_J\) of \(z\). Its node is retained.
Following its parents gives a retained node at each level. Each step
from level \(h+1\) to \(h\) has length at most \(r_h\). Summing these
distances gives \eqref{eq:anc-cov}.
\end{proof}

Guth and Liokumovich~\cite{GL} and Staffa~\cite{StaffaCoarea} choose
coarea levels away from the balls carrying the variation of a family
of \(1\)-cycles. We need such levels simultaneously on all intersections.
For each retained \(e\), put \(B_e:=B_{3ar_e}(c_e)\) and
\(d_e(z):=\dist_g(c_e,z)\). A label \(i=(e,\ell)\) records an open
parameter set \(O_i\subset X\) and a radius \(2ar_e<t_i<3ar_e\).
Write \(e(i):=e\), \(c_i:=c_e\), \(r_i:=r_e\), \(d_i:=d_e\), and
\(U_i:=B_{t_i}(c_i)\). For a nonempty set of labels \(S\), let
\(O_S:=\bigcap_{i\in S}O_i\) and \(U_S:=\bigcap_{i\in S}U_i\), with
\(U_\varnothing:=\M\).

\begin{lemma}\label{lem:cuts}
For each retained \(e\) there is a finite choice of labels for which
the sets \(O_{e,\ell}\) cover \(X\). They can be chosen so that, for each
nonempty \(S\) with \(O_S\ne\varnothing\), the normal chains
\(T(x)\res U_S\) depend flat-continuously on \(x\in O_S\) and have a
common boundary \(b_S\). With \(b_i:=b_{\{i\}}\),
\begin{equation}\label{eq:slice}
 \partial(T(x)\res U_i)=b_i,\qquad
 r_i\Mass(b_i)\leq 8 V_x(B_{e(i)})\quad(x\in O_i).
\end{equation}
On each intersection, for \(x\in O_S\),
\begin{equation}\label{eq:int-bdy}
 \partial(T(x)\res U_S)=b_S=\sum_{i\in S} b_i\res U_{S\setminus\{i\}},
 \qquad \Mass(b_S)\leq\sum_{i\in S}\Mass(b_i).
\end{equation}
\end{lemma}

\begin{proof}
\emph{Step 1. Find annuli on which the cycles agree.}
Fix a retained \(e\). For \(x_0\in X\), take the neighborhood
\(O\) and variation balls \(B_{\rho_h}(z_h)\) of Definition~\ref{def:local}.
Their \(d_e\)-images lie in
\[
 I_{\rm var}:=\bigcup_h[d_e(z_h)-\rho_h,d_e(z_h)+\rho_h],
 \qquad |I_{\rm var}|\leq2\sum_h\rho_h<2\delta .
\]
On \(O\), all \(T(x)\) agree with \(T(x_0)\) on
\(d_e^{-1}(\mathbb R\setminus I_{\rm var})\). Coarea gives
\[
 \int_{2ar_e}^{3ar_e}
 \Mass\bigl(\partial(T(x_0)\res B_t(c_e))\bigr)\,dt
 \leq \|T(x_0)\|(B_e)\leq V_{x_0}(B_e).
\]
Let \(G_{e,x_0}\) consist of those \(t\in(2ar_e,3ar_e)\setminus I_{\rm var}\)
for which \(T(x_0)\res B_t(c_e)\) is normal, \(\|T(x_0)\|(\{d_e=t\})=0\), and
\[
 r_e\Mass\bigl(\partial(T(x_0)\res B_t(c_e))\bigr)\leq4V_{x_0}(B_e).
\]
If \(V_{x_0}(B_e)>0\), coarea bounds the length of the set violating
the inequality by \(r_e/4\). If \(V_{x_0}(B_e)=0\), the slice vanishes
almost everywhere. Since \(100\delta<r_J\leq r_e\), we have \(|G_{e,x_0}|\geq ar_e-2\delta-r_e/4>0\).

Choose an interval \(I\) about a density point of \(G_{e,x_0}\)
with \(\overline I\subset (2ar_e,3ar_e)\setminus I_{\rm var}\).
Then \(|I\cap G_{e,x_0}|>0\). For \(x\in O\),
\((T(x)-T(x_0))\res d_e^{-1}(I)=0\). When \(V_{x_0}(B_e)>0\), shrink
\(O\) so that \(V_x(B_e)>V_{x_0}(B_e)/2\) on \(O\), by weak lower
semicontinuity on the open ball \(B_e\).

By compactness, finitely many such neighborhoods cover \(X\) for each
\(e\). For the corresponding labels \(i=(e,\ell)\), denote the
neighborhood, interval, and base parameter by \(O_i,I_i,x_i\). The set
\(G_i:=I_i\cap G_{e,x_i}\) has positive measure, and
\((T(x)-T(y))\res d_i^{-1}(I_i)=0\) for \(x,y\in O_i\).

\smallskip
\noindent\emph{Step 2. Identify the boundary on each intersection.}
For each nonempty \(S\) with \(O_S\ne\varnothing\), fix \(x_S\in O_S\).
For a normal chain \(C\), the slice at a regular level of \(d_i\) is
\[
 \langle C,d_i,t\rangle:=
 \partial(C\res\{d_i<t\})-(\partial C)\res\{d_i<t\}.
\]
Consider a tuple \((t_i)_i\in\prod_i I_i\) and the corresponding balls
\(U_i\). Fix \(S\) with \(O_S\ne\varnothing\) and set
\(C:=T(x_S)\). For \(D\subseteq S\) and \(i\in S\setminus D\), slicing
at almost every tuple of levels gives normal restrictions and
\[
 \partial(C\res U_{D\cup\{i\}})
 =\partial(C\res U_D)\res U_i+\langle C,d_i,t_i\rangle\res U_D .
\]
Indeed the slice of \(C\res U_D\) agrees with the slice of \(C\) on
\(U_D\). It vanishes outside \(\overline U_D\) and gives zero mass to
\(\partial U_D\) for almost every \(t_i\), by coarea applied to
\(C\res U_D\). Starting with \(\partial C=0\), induction gives
\[
 \partial(T(x_S)\res U_S)
 =\sum_{i\in S}\langle T(x_S),d_i,t_i\rangle\res U_{S\setminus\{i\}}.
\]
By Fubini the preceding formulas hold on a set of full product measure
for each \(S\). There are finitely many \(S\), and \(\prod_i G_i\)
has positive measure. Fix a tuple in this product for which
all the preceding identities hold. For \(O_S\ne\varnothing\), let
\(b_S:=\partial(T(x_S)\res U_S)\) and \(b_i:=b_{\{i\}}\).

For \(x\in O_S\), put \(D:=T(x)-T(x_S)\). For each \(i\in S\),
\(D\res\{d_i\in I_i\}=0\), so \(D\res U_i=D\res B_t(c_i)\)
for every \(t\in I_i\). At almost every such \(t\) the slice is zero.
Since \(\partial D=0\), the restriction formula gives \(\partial(D\res U_i)=0\).
The restricted cycle still vanishes on the other annuli, so induction
over \(i\in S\) gives \(\partial(D\res U_S)=0\). For a single label this
identifies \(b_i=\partial(T(x_i)\res U_i)\). The choice \(t_i\in G_i\)
and the bound \(V_{x_i}(B_{e(i)})\leq2V_x(B_{e(i)})\) on \(O_i\) give
the singleton estimate \eqref{eq:slice}. In the slice expansion at
\(x_S\), each singleton slice equals \(b_i\), since \(x_S\in O_i\).
This proves the identity in \eqref{eq:int-bdy}. The mass bound follows
by restriction and subadditivity.

\smallskip
\noindent\emph{Step 3. Prove flat continuity of the restrictions.}
Take \(D'=T(x)-T(y)\) with \(x,y\in O_i\).
It vanishes on \(\{d_i\in I_i\}\). Given a flat decomposition
\(D'=A'+\partial B'\), coarea gives a regular \(t\in I_i\) with
\[
 \Mass(\langle B',d_i,t\rangle)\leq\frac{2\Mass(B')}{|I_i|}.
\]
At this level the restriction of \(D'\) agrees with that at
\(t_i\). The slice formula gives the flat decomposition
\[
 D'\res U_i=A'\res B_t(c_i)-\langle B',d_i,t\rangle+\partial(B'\res B_t(c_i)).
\]
Taking the infimum over \(A',B'\) gives
\[
 \F_\M(D'\res U_i)\leq\left(1+\frac{2}{|I_i|}\right)\F_\M(D').
\]
Each restricted difference still vanishes on the remaining annuli. Thus
for \(x,y\in O_S\),
\[
 \F_\M\bigl((T(x)-T(y))\res U_S\bigr)
 \leq\prod_{i\in S}\bigl(1+2/|I_i|\bigr)\,\F_\M(T(x)-T(y)).\qedhere
\]
\end{proof}

Fix the covers and cutting balls from Lemma~\ref{lem:cuts}.
We assign each label \(i\) a contraction factor \(s_i(x)\in[0,1]\).
When \(s_i(x)=0\), the portions of the original chain in \(U_i\) will
contract to points. Only labels with \(s_i(x)<1\) contribute filling terms.
For \(0\leq j\leq J+1\), set \(\kappa_j:=\kappa(1+j/(J+1))\).
Apply Lemma~\ref{lem:select} to the retained nodes, the functions \(m_e\),
and the covers \(\{O_{e,\ell}\}_\ell\), with these thresholds. Write
\(f_e,w_{e,\ell}\) for the resulting functions and set \(f_{\pi(e)}=1\)
at roots. For \(i=(e,\ell)\), put
\begin{equation}\label{eq:sel-s}
 s_i(x)=s_{e,\ell}(x):=
 1-f_{\pi(e)}(x)(1-f_e(x))(2w_{e,\ell}(x)-1)_+ .
\end{equation}
Write \(\mathcal A_x:=\{i:s_i(x)<1\}\) for the set of \emph{active labels}.
By \eqref{eq:sel-s}, \(1-s_i\) is supported in \(\spt w_{e,\ell}\subset O_i\).

\begin{lemma}\label{lem:active}
There are geometric constants \(N,C\) such that, at each \(x\in X\),
each ball \(B_{e(i)}\) with \(i\in\mathcal A_x\) meets at most \(N\)
other active balls, all at its own level or an adjacent level. Moreover,
\begin{align}
 \sum_{i\in\mathcal A_x}r_i\Mass(b_i)
 &\leq 8(N+1)A, \label{eq:coarea}\\
 \sum_{i\in\mathcal A_x}r_i^k
 &\leq C\bigl((\varrho+R)R^{k-n}+(A/\kappa)R^k\bigr). \label{eq:sc-cost}
\end{align}
There is an open set \(\mathcal E_x\) such that
\[
 K_\varrho\setminus\mathcal E_x\subseteq\bigcup_{i:s_i(x)=0}U_i,
 \qquad V_x(\mathcal E_x)\leq 2m\kappa .
\]
\end{lemma}

\begin{proof}
\emph{Step 1. Bound the overlap and the two sums.}
Fix \(x\) and evaluate all weights at \(x\). Call a node \(e\) a
\emph{leaf} if \(f_{\pi(e)}>0\) and \(f_e<1\), and denote the set of
leaves by \(\mathcal L_x\). By \eqref{eq:sel-s}, an active label
\(i=(e,\ell)\) has \(e\in\mathcal L_x\) and \(w_{e,\ell}>1/2\).
Thus each node carries at most one active label. If \(e,g\) at
successive levels \(j,j+1\) satisfy the distance condition in
\eqref{eq:mono}, then \(f_g>0\) gives \(m_e\geq m_g>\kappa_{j+1}\)
and hence \(f_e=1\) by \eqref{eq:selmass}.

Two intersecting leaf balls \(B_e,B_f\) have levels differing
by at most one. Indeed, suppose that \(e\)
is at level \(j\), while \(f\) is at level
at least \(j+2\). Let \(g\) be the chosen
ancestor of \(f\) at level \(j+1\).
Here \(r_f\leq\theta^2r_e\) and
\(\dist_g(c_f,c_g)\leq\sum_{h=j+1}^{J-1}r_h\leq\theta r_e/(1-\theta)\).
If \(B_e\cap B_f\ne\varnothing\), then
\[
 \dist_g(c_e,c_g)
 \leq
 \left(3a(1+\theta^2)+\frac{\theta}{1-\theta}\right)r_e
 <Hr_e.
\]
Since \(f\) is a leaf, \(f_{\pi(f)}>0\). Each chosen parent satisfies
the distance bound in \eqref{eq:mono}, so following the parents from
\(\pi(f)\) up to \(g\) gives \(f_g>0\). The bound just proved for
\(c_e,c_g\) then forces \(f_e=1\), contrary to the leaf condition.
Thus each \(B_e\), \(e\in\mathcal L_x\), meets leaf balls only
at its own level and the two adjacent levels. At level \(j'\), their
centers lie in \(B_{3a(r_e+r_{j'})}(c_e)\), and
\(r_e/r_{j'}\leq\theta^{-1}\). Lemma~\ref{lem:nets} therefore bounds
the number of other leaves whose balls meet \(B_e\) by a geometric
integer \(N\). At most \(N+1\) active balls contain any point. Integrating
their indicators and applying \eqref{eq:slice} yields \eqref{eq:coarea},
since
\[
 \sum_{i\in\mathcal A_x}r_i\Mass(b_i)
 \leq 8\int_\M\sum_{i\in\mathcal A_x}\mathbf1_{B_{e(i)}}\,dV_x
 \leq 8(N+1)V_x(\M).
\]

For a leaf \(e\) at level \(j+1\), its parent satisfies
\(m_{\pi(e)}>\kappa_j\geq\kappa\). At level \(j\) the supports of the
cutoffs have bounded overlap by the packing bound in Lemma~\ref{lem:nets}, so
\[
 \kappa\,\#\{g\in\mathcal N'_j:m_g>\kappa\}
 \leq \sum_{g\in\mathcal N'_j}m_g
 =\int_\M\sum_{g\in\mathcal N'_j}\chi_g\,dV_x\leq CA .
\]
Each parent has a bounded number of children. Counting roots separately gives
\[
 \sum_{i\in\mathcal A_x}r_i^k
 \leq \#\mathcal N'_0\,R^k+C\frac A\kappa\sum_{j=1}^J r_j^k .
\]
Now \eqref{eq:sc-cost} follows from \eqref{eq:roots} and
\(\sum_{j=1}^J r_j^k\leq R^k\theta^k/(1-\theta^k)\).

\smallskip
\noindent\emph{Step 2. Cover the complement of the exceptional set.}
Define the exceptional indices by
\[
 \mathcal D_x:=\{e:0<f_e<1\}\ \cup\
 \{e\in\mathcal L_x:f_e=0,\ \#\{\ell:w_{e,\ell}>0\}\geq2\}.
\]
Each index contributes at least one to \eqref{eq:sel-dim}, so
\(\#\mathcal D_x\leq m\). For each \(e\in\mathcal D_x\) at level \(j\),
\eqref{eq:selmass} gives \(m_e(x)<\kappa_{j+1}\leq2\kappa\).
Since \(\chi_e=1\) on \(B_{4ar_e}(c_e)\), we have
\[
 \mathcal E_x:=\bigcup_{e\in\mathcal D_x} B_{4ar_e}(c_e),\qquad
 V_x(\mathcal E_x)\leq\sum_{e\in\mathcal D_x}m_e(x)\leq2m\kappa.
\]
We claim that \(K_\varrho\setminus\mathcal E_x\subseteq\bigcup_{i:s_i=0}U_i\).
Given \(z\in K_\varrho\setminus\mathcal E_x\), take its chain
\(e_0,\ldots,e_J\) from \eqref{eq:anc-cov}. Since \(m_{e_J}<\kappa\),
\eqref{eq:selmass} gives \(f_{e_J}=0\). Set
\(j:=\min\{h:f_{e_h}<1\}\) and \(e:=e_j\). Then \(f_{\pi(e)}=1\),
including the root convention. By \eqref{eq:anc-cov},
\(\dist_g(z,c_e)\leq r_e/(1-\theta)<2ar_e\). Thus \(e\notin\mathcal D_x\).
It follows that \(f_e=0\) and a unique \(\ell\) has \(w_{e,\ell}=1\).
For \(i=(e,\ell)\), \eqref{eq:sel-s} gives \(s_i=0\), and
\(t_i>2ar_e\) gives \(z\in U_i\).
\end{proof}

We next fill the boundaries on intersections of active cutting balls.
Fix an order on the labels. For \(x\in X\), put
\[
 \mathscr S_x:=\{\varnothing\ne S\subseteq\mathcal A_x:U_S\ne\varnothing\},
 \qquad \mathscr S:=\bigcup_{x\in X}\mathscr S_x .
\]
For \(S\in\mathscr S_x\), we have \(x\in O_S\), so Lemma~\ref{lem:cuts}
defines \(b_S\) for every \(S\in\mathscr S\). Let \(i_0=i_0(S)\) be the
first label of minimum radius in \(S\), and put \(K:=\theta^{-1}\).
Since the balls \(B_{e(i)}\) for \(i\in S\) contain \(U_S\),
Lemma~\ref{lem:active} gives
\[
 |S|\leq N+1,\qquad r_{i_0}\leq r_i\leq K r_{i_0}\quad(i\in S).
\]
The factor \(2^{|S|}\) in the next estimate counts the terms in
the ordered product from Lemma~\ref{lem:ordrep}.

\begin{lemma}\label{lem:fcost}
For each \(0<\tau<1\) there are fixed normal \(k\)-chains \(K_S\),
\(S\in\mathscr S\), with \(\partial K_S=b_S\) and
\(\spt K_S\subset B_{c_1r_{i_0}}(c_{i_0})\), where \(c_1\) is the
support constant of Lemma~\ref{lem:cap}. Uniformly for \(x\in X\),
\[
 \sum_{S\in\mathscr S_x}2^{|S|}\Mass(K_S)
 \leq C\tau A+C_\tau\bigl((\varrho+R)R^{k-n}+(A/\kappa)R^k\bigr).
\]
Here \(C\) is geometric and \(C_\tau\) depends only on the geometry and \(\tau\).
\end{lemma}

\begin{proof}
The cycle \(b_S\) is supported in \(\overline{U_S}\), which lies in
\(B_{3ar_{i_0}}(c_{i_0})\) since \(t_{i_0}<3ar_{i_0}\).
When \(k=1\), \(b_S\) has augmentation zero because it is a boundary.
Choose \(R_0\) below the geometric radius in Lemma~\ref{lem:cap}.
That lemma gives a filling \(K_S\) in the stated ball with
\[
 \Mass(K_S)\leq \tau r_{i_0}\Mass(b_S)+C_\tau r_{i_0}^k
 \leq \tau\sum_{i\in S}r_i\Mass(b_i)+C_\tau r_{i_0}^k
\]
by \eqref{eq:int-bdy}. This choice is independent of \(x\).

Fix \(i\in\mathcal A_x\). Any \(S\in\mathscr S_x\) containing \(i\)
consists of \(i\) and a subset of its at most \(N\) neighbors. Thus
\[
 \sum_{\substack{S\in\mathscr S_x\\i\in S}}2^{|S|}
 \leq 2\sum_{j=0}^N\binom Nj2^j=2\cdot3^N .
\]
This also bounds the sum over \(S\) with \(i_0(S)=i\). Summing the
individual filling estimates gives
\[
 \sum_{S\in\mathscr S_x}2^{|S|}\Mass(K_S)
 \leq 2\cdot3^N\sum_{i\in\mathcal A_x}
              \bigl(\tau r_i\Mass(b_i)+C_\tau r_i^k\bigr).
\]
Apply \eqref{eq:coarea} to the first summands and \eqref{eq:sc-cost} to the second.
\end{proof}

Fix the fillings from Lemma~\ref{lem:fcost}. For \(x\in O_S\), the
chain \(T(x)\res U_S-K_S\) is closed. Applying radial contractions to
these cycles gives the correction terms in \eqref{eq:ord-rep}.

\begin{lemma}\label{lem:rhom}
There is a flat homotopy with bounded mass and no concentration of mass
from \(T\) to a family \(Z\) satisfying \eqref{eq:st-spt} for a geometric
constant \(c\). For every \(x\in X\),
\[
 \Mass(Z(x))\leq L+2m\kappa+
                   \sum_{S\in\mathscr S_x}2^{|S|}\Mass(K_S).
\]
\end{lemma}

\begin{proof}
\emph{Step 1. Construct the radial maps on the overlaps.}
Set \(C_*:=c_1+3a(K+1)+1\) and \(\Lambda:=C_*+6a\).
Fix \(S\in\mathscr S\) and write \(i_0=i_0(S)\).
Since \(U_S\ne\varnothing\), every \(i\in S\) satisfies
\(\dist_g(c_i,c_{i_0})\leq 3a(r_i+r_{i_0})\leq3a(K+1)r_{i_0}\).
The ball
\[
 \mathcal B_S:=B_{C_*r_{i_0}}(c_{i_0})
\]
contains \(\overline{U_S}\), \(\spt K_S\), and all the centers \(c_i\),
\(i\in S\). For every \(i\in S\) it lies in \(B_{\Lambda r_i}(c_i)\), since
\[
 C_*r_{i_0}+\dist_g(c_i,c_{i_0})
 \leq C_*r_{i_0}+3a(r_i+r_{i_0})\leq\Lambda r_i .
\]
Decrease \(R_0\) so that on every ball of radius at most \(2\Lambda R_0\)
centered at \(c\), normal coordinates
are defined, the ball is strongly convex, and
\(\operatorname{Hess}(\tfrac12\dist_g(c,\cdot)^2)\geq g/2\), as in the proof of
\eqref{eq:rad-Jac}. For each label put \(h_i:=\Lambda r_i\)
and \(\beta_i(u):=\min\{1,(u/h_i-1)_+\}\). For \(0\leq s\leq1\)
define \(P_i(s):\M\to\M\) by
\[
 P_i(s)(z):=
 \begin{cases}
 \exp_{c_i}\!\big((s+(1-s)\beta_i(d_i(z)))\,\exp_{c_i}^{-1}(z)\big),
                        & d_i(z)<2h_i,\\
 z,                     & d_i(z)\geq2h_i .
 \end{cases}
\]
The radial multiplier equals \(s\) up to radius \(h_i\) and \(1\) at
\(2h_i\). In the intervening annulus the differential in normal
coordinates has norm at most \(1+2h_i/h_i=3\), since the multiplier
has slope at most \(1/h_i\). This bounds \(\operatorname{Lip}(P_i(s))\)
uniformly in \(i,s\).
For \(i\in S\), the ball \(\mathcal B_S\subset B_{h_i}(c_i)\) is strongly
convex and contains \(c_i\). Hence \(P_i(s)\) sends \(\mathcal B_S\)
into itself along radial geodesics and has \(k\)-Jacobian at most
\(s^{k/2}\) there by \eqref{eq:rad-Jac}. All partial compositions
preserve this ball. The constants \(C_*,\Lambda,R_0\) are independent of \(\tau\).

\smallskip
\noindent\emph{Step 2. Bound the support and mass of the deformed cycles.}
For \(S\in\mathscr S\) and \(x\in O_S\), put \(D_S(x):=T(x)\res U_S-K_S\).
By Lemma~\ref{lem:cuts} and \(\partial K_S=b_S\), this is a
flat-continuous family of cycles supported in \(\mathcal B_S\).
Set \(A_i(x):=P_i(s_i(x))_\#-\Id\), and use the ordered products
\(A_S(x)\) of Lemma~\ref{lem:ordrep}. Define
\begin{equation}\label{eq:boolfam}
 Z(x):=T(x)+\sum_{S\in\mathscr S_x} A_S(x)D_S(x).
\end{equation}
Each correction \(A_S(x)D_S(x)\) is a cycle supported in
\(\overline{\mathcal B_S}\), since
the maps indexed by \(S\) preserve \(\mathcal B_S\). For
\(z\in\overline{\mathcal B_S}\), the choice of the retained center gives
\[
 \dist_g(z,\Sigma)\leq C_*r_{i_0}+\dist_g(c_{i_0},K_\varrho)+\varrho
                  \leq\varrho+(C_*+C_0)R .
\]
This proves \eqref{eq:st-spt} with \(c=C_*+C_0\).

Fix \(x\in X\) and apply Lemma~\ref{lem:ordrep} to the active labels,
taking zero fillings for empty intersections. For \(I\subseteq\mathcal A_x\),
put \(E_I:=U_I\setminus\bigcup_{i\in\mathcal A_x\setminus I}U_i\).
If \(E_I\ne\varnothing\) and some \(i\in I\) has \(s_i(x)=0\), then
\(I\in\mathscr S_x\) and \(P_i(0)\) is constant on \(\mathcal B_I\).
Hence the term on \(E_I\) vanishes. The remaining pieces lie outside
\(\bigcup_{i:s_i(x)=0}U_i\). By Lemma~\ref{lem:active}, they are contained
in \((\M\setminus K_\varrho)\cup\mathcal E_x\). Thus, writing
\(s_i=s_i(x)\),
\begin{equation}\label{eq:srcost}
 \sum_{I\subseteq\mathcal A_x}
 \Mass\left(\prod_{i\in I}^{\leftarrow}P_i(s_i)_\#
                         (T(x)\res E_I)\right)
 \leq \|T(x)\|(\M\setminus K_{\varrho})+V_x(\mathcal E_x)
 \leq L+2m\kappa .
\end{equation}
For the filling terms, Lemma~\ref{lem:ordrep} gives
\(\Mass(A_S(x)K_S)\leq2^{|S|}\Mass(K_S)\). Adding these bounds
to \eqref{eq:srcost} proves the asserted estimate for \(Z\).

\smallskip
\noindent\emph{Step 3. Construct the flat homotopy.}
For \(0\leq t\leq1\) set \(s_i(x,t):=1-t(1-s_i(x))\). For each
fixed \(S\in\mathscr S\) put
\[
 G_S(x,t):=
 \begin{cases}
 \displaystyle
 \left(\prod_{i\in S}^{\leftarrow}
       (P_i(s_i(x,t))_\#-\Id)\right)D_S(x), &x\in O_S,\\
 0, &x\notin O_S .
 \end{cases}
\]

For a closed chain \(C\) supported in \(\mathcal B_S\) and \(i\in S\),
the radial homotopy formula gives, for \(0\leq s,s'\leq1\),
\[
 \F_\M(P_i(s)_\#C-P_i(s')_\#C)
 \leq \Lambda r_i |s-s'|\,\Mass(C).
\]
Indeed the radial paths have speed at most \(\Lambda r_i\), and the
spatial derivatives have norm at most one there. For any two such
cycles \(C,C'\), pushing forward a flat decomposition and using the global
Lipschitz bound for \(P_i(s)\) gives, uniformly in \(s\),
\[
 \F_\M(P_i(s)_\#(C-C'))\leq C_\M\F_\M(C-C').
\]

The two estimates give joint flat continuity in \(s,C\) on bounded-mass
cycles supported in \(\mathcal B_S\). Since
\(\Mass(D_S(x))\leq A+\Mass(K_S)\), the finite products defining \(G_S\)
are flat-continuous on \(O_S\times[0,1]\). Indeed, each intermediate
chain is closed, is supported in \(\mathcal B_S\), and has mass at most
twice that of the preceding chain.
If some \(s_i(x)=1\), its factor is \(\Id-\Id=0\). The closure of
the set on which all \(s_i(x)<1\), \(i\in S\), lies in
\(\bigcap_{i\in S}\spt(1-s_i)\subset O_S\). Hence extension by zero is
continuous across the boundary of \(O_S\).
Define the homotopy by
\[
 \mathcal H(x,t):=T(x)+\sum_{S\in\mathscr S}G_S(x,t).
\]
Then \(\mathcal H(x,0)=T(x)\), \(\mathcal H(x,1)=Z(x)\), and
\(\partial\mathcal H(x,t)=0\). The \(k\)-Jacobian bound on
\(\mathcal B_S\) gives the uniform mass bound
\[
 \sup_{x,t}\Mass(\mathcal H(x,t))
 \leq A+\sum_{S\in\mathscr S}2^{|S|}\bigl(A+\Mass(K_S)\bigr)<\infty .
\]

To check \eqref{eq:no-conc}, expand \(\mathcal H\) into pushforwards of
\(C=T(x)\res U_S\) and \(C=K_S\), in addition to the original \(T(x)\).
For \(S'\subseteq S\), let \(P\) be the ordered composition of
\(P_i(s_i(x,t))\) for \(i\in S'\), and set \(p:=\prod_{i\in S'}s_i(x,t)\),
with \(p=1\) for the empty composition.
By \eqref{eq:rad-Jac}, \(\Mass(P_\# C)\leq p^{k/2}\Mass(C)\).
Fix \(0<\gamma<1\). If \(p\geq\gamma\), every \(i\in S'\) has
\(s_i(x,t)\geq\gamma\). In normal coordinates the inverse radial map is
\(v\mapsto v/s_i(x,t)\). Let \(L_0\geq1\) bound the Lipschitz constants
of the charts and their inverses. Since \(|S'|\leq N+1\), we have
\(\operatorname{Lip}(P^{-1})\leq L_\gamma:=(L_0^2/\gamma)^{N+1}\)
on \(P(\mathcal B_S)\). Hence the preimage in
\(\mathcal B_S\) of a ball of radius \(h\), if nonempty, lies in some
ball of radius \(2L_\gamma h\). The area formula gives
\[
 \|P_\#C\|(B_h(z))\leq
 \begin{cases}
 \gamma^{k/2}\Mass(C),&p<\gamma,\\
 \displaystyle\sup_w\|C\|(B_{2L_\gamma h}(w)),&p\geq\gamma .
 \end{cases}
\]
The restrictions of \(T(x)\) are dominated by \(V_x\), and the finitely
many fixed \(K_S\) have nonatomic mass. Thus the second bound tends to
zero uniformly as \(h\downarrow0\) for fixed \(\gamma\). Summing the
first bound over the same partial compositions gives
\[
 \limsup_{h\downarrow0}\sup_{x,t,z}\|\mathcal H(x,t)\|(B_h(z))
 \leq \gamma^{k/2}\sum_{S\in\mathscr S}2^{|S|}\bigl(A+\Mass(K_S)\bigr).
\]
Letting \(\gamma\downarrow0\) proves \eqref{eq:no-conc} throughout the homotopy.
\end{proof}

\begin{proof}[Proof of Proposition~\ref{prop:step}]
Let \(C>0\) be the geometric constant in Lemma~\ref{lem:fcost} and take
\(\tau:=\min\{1/2,\epsilon/(4C)\}\). With these fillings,
Lemma~\ref{lem:rhom} gives the required homotopy and the support bound
\eqref{eq:st-spt}. For its endpoint the two lemmas give
\[
 \sup_x\Mass(Z(x))\leq L+2m\kappa+C\tau A+
 C_\tau\bigl((\varrho+R)R^{k-n}+(A/\kappa)R^k\bigr).
\]
Since \(2m\kappa=\epsilon A/4\) and \(A/\kappa=8m/\epsilon\),
this proves \eqref{eq:st-mass} with \(C_\epsilon=8C_\tau/\epsilon\).
The constants \(c\) and \(R_0\) were chosen independently of \(\tau\)
and \(\epsilon\).
\end{proof}

\subsection{Restoring mass continuity}\label{sub:cont}

The family \(Z\) in Proposition~\ref{prop:step} is flat-continuous and
agrees with \(T\) outside \(K_{\varrho+cR}\). To repeat the deformation
we need a mass-continuous approximation of \(Z\) with control on this
exterior region. The next lemma estimates the approximation error on a
prescribed Borel set.

\begin{lemma}\label{lem:restor}
Let \(X\) be a finite cubical complex of dimension \(m\) and consider
two maps \(F,\Phi:X\to\Z_k(\M;\mathbb{Z}_2)\). Assume that \(F\) is
flat-continuous with no concentration of mass and maximum mass at most
\(A\), and that \(\Phi\) is mass-continuous.
Suppose a Borel set \(E\subset \M\) satisfies
\[
 \sup_x\Mass\bigl((F(x)-\Phi(x))\res E\bigr)\leq\zeta.
\]
Given \(\varepsilon,\gamma>0\), there is a mass-continuous map
\(H:X\to\Z_k(\M;\mathbb{Z}_2)\) satisfying
\begin{gather*}
 \sup_x\F_\M(H(x)-F(x))<\gamma,\qquad
 \sup_x\Mass(H(x))\leq A+\varepsilon,\\
 \sup_x\Mass\bigl((H(x)-F(x))\res E\bigr)\leq C_m\zeta+\varepsilon .
\end{gather*}
The constant \(C_m\) is independent of localization
scales and of the fineness of all parameter subdivisions.
\end{lemma}

\begin{proof}
Let \(\delta_{\rm A}>0\) and \(C_0\geq1\) be the fineness threshold and
cell oscillation constant from Lemma~\ref{lem:alm} for the ambient
parameter cube. Set
\[
 \alpha:=\tfrac14\min\{\varepsilon,\gamma\},\qquad
 \omega_F(\delta):=\sup_{x,z}\|F(x)\|(B_\delta(z)).
\]
Since \(\omega_F(\delta)\to0\), choose \(\delta>0\) and then \(e>0\)
so that
\[
 e<\alpha,\qquad
 h:=2^{m+1}N_m\omega_F(\delta)+2e<\min\{\delta_{\rm A},\alpha/C_0\}.
\]
Choose \(\nu>0\) with \(2^m\nu<\alpha\). By uniform continuity we can
subdivide \(X\) so that on every old cell \(\sigma\),
\(\operatorname{osc}_{\Mass}(\Phi|_\sigma)<\nu\) and
\(\operatorname{osc}_{\F_\M}(F|_\sigma)<\min\{\alpha,h_0\}\),
where \(h_0\) is the threshold of Lemma~\ref{lem:paste} for \(\delta,e\).
Apply that lemma to the vertex values of \(F\), obtaining \(\phi\).

If \(u\) is an old vertex and \(x\) belongs to the
same old cell, then
\[
 \Mass\bigl((F(u)-F(x))\res E\bigr)
 \leq 2\zeta+\Mass(\Phi(u)-\Phi(x))
 <2\zeta+\nu.
\]
Thus the partition in \eqref{eq:pasting} gives, for any
refined vertex \(v\) in that cell,
\[
 \Mass\bigl((\phi(v)-F(x))\res E\bigr)
 \leq 2^m(2\zeta+\nu)+e.
\]

Let \(K_\tau\) be the union of the carrier balls
of a refined cell \(\tau\). For every vertex
\(v\in\tau_0\), the pasting formula gives
\[
 \|\phi(v)\|(K_\tau)
 \leq 2^mN_m\omega_F(\delta)+e.
\]
The support of \(\phi(v)-\phi(w)\) lies in \(K_\tau\) for \(v,w\in\tau_0\).
Thus
\[
 \Mass(\phi(v)-\phi(w))
 \leq\|\phi(v)\|(K_\tau)+\|\phi(w)\|(K_\tau)\leq h .
\]
Since \(h<\delta_{\rm A}\), Lemma~\ref{lem:alm} gives an extension
\(H\) with \(\operatorname{osc}_{\Mass}(H|_\tau)\leq C_0h\)
on each refined cell.

For \(x\in\tau\), choose \(v\in\tau_0\), an old cell containing \(\tau\),
and a vertex \(u\) of that old cell. By the estimates above,
\begin{align*}
 \Mass(H(x))
 &\leq C_0h+\Mass(\phi(v))\leq C_0h+A+e<A+\varepsilon,\\
 \Mass\bigl((H(x)-F(x))\res E\bigr)
 &\leq C_0h+2^m(2\zeta+\nu)+e<2^{m+1}\zeta+\varepsilon.
\end{align*}
By Lemma~\ref{lem:paste}, \(\F_\M(\phi(v)-F(u))<e\), and on the
old cell \(\F_\M(F(u)-F(x))<\alpha\). The triangle inequality gives
\[
 \F_\M(H(x)-F(x))\leq\Mass(H(x)-\phi(v))+e+\alpha
                    \leq C_0h+e+\alpha<\gamma .
\]
This gives all three estimates with \(C_m=2^{m+1}\).
\end{proof}

We now combine Propositions~\ref{prop:prep} and~\ref{prop:step} with
Lemma~\ref{lem:restor}. The resulting mass-continuous family satisfies
the two estimates needed for the next step, one for the exterior mass
and one for the excess.

\begin{lemma}\label{lem:iter}
Let \(X\) be a finite cubical complex of dimension \(m\geq1\), and let
\(\Phi:X\to\Z_k(\M;\mathbb{Z}_2)\) be mass-continuous.
Let \(\varrho>0\) and \(L,\mu\geq0\), and suppose
\[
 \sup_X\Mass(\Phi)\leq L+\mu,\qquad
 \sup_x\|\Phi(x)\|(\M\setminus K_{\varrho})\leq L.
\]
With \(c,R_0\) from Proposition~\ref{prop:step}, for
\(0<\epsilon<1\), \(0<R<R_0\), and \(t>0\),
set \(L_+:=L+t\) and \(\varrho_+:=\varrho+cR\). There is a mass-continuous
family \(\Phi_+\) flat-homotopic to \(\Phi\) with
\[
 \sup_x\|\Phi_+(x)\|(\M\setminus K_{\varrho_+})\leq L_+ .
\]
For the excess \(\mu_+:=(\sup_X\Mass(\Phi_+)-L_+)_+\), there is a
constant \(C_\epsilon\) independent of \(L,\mu,m,t\) such that
\begin{equation}\label{eq:iterate}
 \mu_+\leq
 \epsilon(L+\mu+1)+
 C_\epsilon\big(\varrho R^{k-n}+R^{k-n+1}+mR^k\big).
\end{equation}
\end{lemma}

\begin{proof}
Set \(A:=L+\mu+1\) and \(\kappa:=\epsilon A/(8m)\).
By the finite mass net estimate in the proof of Lemma~\ref{lem:detect},
\(\Phi\) satisfies \eqref{eq:no-conc}. Choose an integer \(J\geq0\)
so that \(r_J:=128^{-J}R\) satisfies
\[
 \sup_{x,z}\|\Phi(x)\|(B_{16r_J}(z))<\frac{\kappa}{2},
\]
and fix \(0<\delta<r_J/100\). With \(C_m\) from Lemma~\ref{lem:restor},
choose the approximation errors in advance by
\[
 0<\zeta<\min\left\{1,\frac{\kappa}{2},\frac{t}{4(C_m+1)}\right\},
 \qquad \sigma=\frac{t}{4}.
\]
Apply Proposition~\ref{prop:prep} with \(\delta,\zeta\). By
\eqref{eq:control}, \(V_x(\M)\leq L+\mu+\zeta<A\), and
\[
 \sup_{x,z} V_x(B_{16r_J}(z))
 \leq \sup_{x,z}\|\Phi(x)\|(B_{16r_J}(z))+\zeta<\kappa .
\]
The same domination on \(\M\setminus K_\varrho\) gives exterior mass at
most \(L+\zeta\) for \(T\). Proposition~\ref{prop:step} therefore gives \(Z\) with
\[
 \sup_X\Mass(Z)
 \leq L+\zeta+\epsilon A+
 C_\epsilon\big(\varrho R^{k-n}+R^{k-n+1}+mR^k\big).
\]
Set \(E:=\M\setminus K_{\varrho+cR}\). By \eqref{eq:st-spt},
\((Z(x)-\Phi(x))\res E=(T(x)-\Phi(x))\res E\), whose mass is
less than \(\zeta\) by \eqref{eq:control}. Apply Lemma~\ref{lem:restor}
to \(F=Z\) with reference family \(\Phi\), mass tolerance \(\sigma\), and
flat tolerance \(\gamma_X\) from the proof of Proposition~\ref{prop:prep}.
The resulting mass-continuous family \(\Phi_+\) satisfies
\begin{align*}
 \sup_X\Mass(\Phi_+) &\leq \sup_X\Mass(Z)+\sigma,\\
 \sup_x\Mass\bigl((\Phi_+(x)-\Phi(x))\res E\bigr)
 &\leq C_m\zeta+\sigma+\zeta .
\end{align*}
Since \((C_m+1)\zeta+\sigma<t\) and \(E\subseteq\M\setminus K_\varrho\),
the exterior mass of \(\Phi_+\) is at most \(L+t\).
The total mass estimate for \(Z\) and \(\zeta+\sigma<t\) give
\eqref{eq:iterate} upon subtracting \(L+t\) and taking the positive part.
Finally, \(Z\) and \(\Phi_+\) have bounded mass and uniform flat distance
less than \(\gamma_X\), so they are flat-homotopic. Together with the
homotopies from Propositions~\ref{prop:prep} and~\ref{prop:step} this
joins \(\Phi\) to \(\Phi_+\).
\end{proof}

\subsection{Iterating the excess estimate}\label{sub:iter}

We halve the upper bound for the excess at each application of
Lemma~\ref{lem:iter} until it reaches a threshold independent of the
initial mass. The scales increase geometrically, so their sum is
bounded by a fixed multiple of the largest scale. This controls the
total enlargement of the neighborhood of the faces.

\begin{proof}[Proof of Proposition~\ref{thm:reduce}]
Fix \(\epsilon=\frac{\eta}{16}\) in Lemma~\ref{lem:iter} and let \(c,R_0\)
be its constants. Write \(r_{\mathrm c}\) for the convexity radius of \(\M\)
and set \(b=(1-2^{-\frac{1}{n-k}})^{-1}\). Choose \(0<s\leq1\) so that
\[
 s\max\{1,(r_{\mathrm c}/4)^{1/n}\}
 <\min\{R_0,r_{\mathrm c}/(2cb)\}.
\]
For \(m=\dim X\geq1\), set
\begin{equation}\label{eq:bal-scl}
 \ell=s\max\left\{\left(\frac{\varrho}{m}\right)^{\frac{1}{n}},
                     m^{-\frac{1}{n-1}}\right\},\qquad Q=s^{-n}m\ell^k .
\end{equation}
Since \(\varrho<r_{\mathrm c}/4\) and \(m\geq1\), we have \(\ell<R_0\)
and \(\varrho+cb\ell<r_{\mathrm c}\). The two lower bounds for \(\ell/s\)
give \(\varrho\leq m(\ell/s)^n\) and \(1\leq m(\ell/s)^{n-1}\). Hence
\begin{equation}\label{eq:balcost}
 \varrho\ell^{k-n}\leq Q,\qquad \ell^{k-n+1}\leq sQ\leq Q.
\end{equation}

Put
\[
 B=\tfrac{\eta}{2}(L+2)+8C_\epsilon(3+cb)Q,\qquad
 u_0=\bigl(\sup_X\Mass(\Phi)-L\bigr)_+ .
\]
Set \(u_j:=2^{-j}u_0\) and \(N:=\min\{j\geq0:u_j\leq B\}\). If
\(u_0\leq B\) then \(N=0\) and we take \(\widetilde\Phi=\Phi\).
For \(0\leq j<N\) prescribe the radius and the exterior increment by
\[
 R_j=\ell\left(\frac{B}{u_j}\right)^{\frac{1}{n-k}},\qquad t_j=2^{-j-1}.
\]
When \(N>0\), successive radii increase by \(2^{1/(n-k)}\) and
\(R_{N-1}<\ell\). Thus \(\sum_{j<N} R_j\leq b\ell\), also for
\(N=0\) by the empty sum convention. At step \(j\) the neighborhood of
\(\Sigma\) has width \(\varrho_j:=\varrho+c\sum_{i<j}R_i\leq\varrho+cb\ell\),
and the exterior bound is \(L_j:=L+\sum_{i<j}t_i\leq L+1\).

Set \(\Phi_0:=\Phi\). At step \(j<N\), apply Lemma~\ref{lem:iter}
to \(\Phi_j\) with exterior bound \(L_j\), excess bound \(u_j\),
neighborhood \(K_{\varrho_j}\), radius \(R_j\), and tolerance \(t_j\).
Denote the resulting family by \(\Phi_{j+1}\). The induction bounds are
\[
 \sup_x\|\Phi_j(x)\|(\M\setminus K_{\varrho_j})\leq L_j,\qquad
 \bigl(\sup_X\Mass(\Phi_j)-L_j\bigr)_+\leq u_j .
\]
Both hold at \(j=0\), and the lemma gives the next exterior bound.
Write \(v=\frac{u_j}{B}>1\). Since \(R_j=\ell v^{-\frac{1}{n-k}}\),
\eqref{eq:balcost} gives
\begin{align*}
 \varrho_jR_j^{k-n}&\leq(1+cb)Qv,\\
 R_j^{k-n+1}&=\ell^{k-n+1}v^{\frac{n-k-1}{n-k}}\leq Qv,\\
 mR_j^k&=s^nQv^{-\frac{k}{n-k}}\leq Qv.
\end{align*}
Thus the geometric contribution in \eqref{eq:iterate} is at most
\(C_\epsilon(3+cb)Q\,u_j/B\leq u_j/8\). Also
\(\epsilon(L_j+1)\leq\eta(L+2)/16\leq B/8\). Since \(B<u_j\),
\[
 \bigl(\sup_X\Mass(\Phi_{j+1})-L_{j+1}\bigr)_+
 \leq B/8+\epsilon u_j+u_j/8\leq 5u_j/16\leq u_{j+1}.
\]
This closes the induction. The concatenated flat homotopies join \(\Phi\)
to \(\widetilde\Phi:=\Phi_N\), and
\(\sup_X\Mass(\Phi_N)\leq L_N+u_N\leq L+1+B\).
By \eqref{eq:bal-scl},
\[
 Q=s^{k-n}\max\{\varrho^{\frac{k}{n}}m^{\frac{n-k}{n}},
                     m^{\frac{n-k-1}{n-1}}\}.
\]
Substituting this identity in \(B\) gives \eqref{eq:reduce}, since \(s\)
is independent of \(m,\varrho,L\).
\end{proof}

If \(X\) is zero-dimensional, apply Proposition~\ref{thm:reduce} to
\((x,t)\mapsto\Phi(x)\) on the one-dimensional complex \(X\times[0,1]\).
Restricting the family and the homotopy to \(X\times\{0\}\) gives a
deformed family of maximum mass at most \((1+\eta)L+C_\eta(\varrho^{k/n}+2)\).

\section{The upper bound}\label{sec:asymp}

\subsection{Closed manifolds}

Let \(\M\) be closed. For \(0<\alpha<1\), fix a triangulation as in
Section~\ref{sub:geom}. For each \(\rho>0\), take the comparison domain
\(\Omega_\rho\) from Lemma~\ref{sub:model}. For each integer
\(p\geq1\) and each \(0<\varrho_0<\varrho_{\max}/4\),
Proposition~\ref{prop:glue} gives the \(p\)-sweepout \(\Phi_p\).
Using \eqref{eq:transf} for the exterior mass bound, apply
Proposition~\ref{thm:reduce} to \(\Phi_p\) with \(0<\eta<1\),
\(m=(n-k)p\), and \(L=L_p\).
The resulting mass-continuous family \(\widetilde{\Phi}_p\) is flat-homotopic
to \(\Phi_p\). By homotopy invariance and \eqref{eq:pull},
\((\widetilde{\Phi}_p^*\lambda_{\M,k})^p
 =(\Phi_{\Omega_\rho,p}^*\lambda_{\Omega_\rho,k})^p\ne0\),
so \(\widetilde{\Phi}_p\) is an admissible \(p\)-sweepout.
By Definition~\ref{def:width},
\begin{equation}\label{eq:up-comp}
 \omega_p^k(\M,g)\leq (1+\eta)L_p+
 C_{\eta,\Sigma}\bigl(\varrho_0^{\frac{k}{n}}[(n-k)p]^{\frac{n-k}{n}}+
                      [(n-k)p]^{\frac{n-k-1}{n-1}}+1\bigr).
\end{equation}
Divide by \(p^{\frac{n-k}{n}}\). Since \(\frac{n-k-1}{n-1}<\frac{n-k}{n}\)
and \(\Omega_\rho\) is a Lipschitz domain homeomorphic to a ball,
the Euclidean Weyl law \eqref{eq:euc-law} gives
\[
 \limsup_{p\to\infty}p^{-\frac{n-k}{n}}\omega_p^k(\M,g)
 \leq (1+\eta)(1+\alpha)^k a_{n,k}|\Omega_\rho|^{\frac{k}{n}}
       +C_{\eta,\Sigma}(n-k)^{\frac{n-k}{n}} \varrho_0^{\frac{k}{n}} .
\]

First let \(\varrho_0\downarrow0\), keeping
\(\alpha,\rho,\eta,\Sigma\) fixed.
By \eqref{eq:mod-vol},
\(|\Omega_\rho|\leq(1+\alpha)^n\Vol_g(\M)+\rho\). Letting
\(\rho\downarrow0\) gives the upper bound
\((1+\eta)(1+\alpha)^{2k}a_{n,k}\Vol(\M)^{\frac{k}{n}}\).
Letting \(\eta\downarrow0\) and then
\(\alpha\downarrow0\) yields
\begin{equation}\label{eq:upper}
 \limsup_{p\to\infty}
 p^{-\frac{n-k}{n}}\omega_p^k(\M,g)
       \leq a_{n,k}\Vol(\M)^{\frac{k}{n}} .
\end{equation}

Together with Proposition~\ref{prop:lower}, this proves
Theorem~\ref{thm:weyl} for closed manifolds.

\subsection{Manifolds with boundary}

Let \(\M\) have nonempty smooth
boundary. For every \(\rho>0\)
there is a closed connected
Riemannian manifold \((N_\rho,g_\rho)\)
containing \(\M\) as a domain, with
\[
 g_\rho|_\M=g,\qquad
 \Vol(N_\rho)<\Vol(\M)+\rho.
\]
Take \(N_\rho\) to be the smooth double and let \(\bar g\) be a smooth
metric on it extending \(g\). In the second copy \(\M'\) choose a relatively
open neighborhood \(C\) of \(\partial\M\) with \(\Vol_{\bar g}(C)<\rho/2\).
Take a smooth \(0\leq\chi\leq1\) equal to one on a neighborhood
of \(\M\) and zero on \(\M'\setminus C\). Choose \(0<\gamma<1\)
so that \(\gamma^n\Vol_{\bar g}(\M')<\rho/2\), and set
\[
 g_\rho:=(\chi+(1-\chi)\gamma)^2\bar g .
\]
Then \(g_\rho|_\M=g\) and
\(\Vol_{g_\rho}(\M')\leq\Vol_{\bar g}(C)+\gamma^n\Vol_{\bar g}(\M')<\rho\).

Let \(\Phi:X\to\Z_k(N_\rho;\mathbb{Z}_2)_0\) be a mass-continuous
\(p\)-sweepout. For \(\zeta,h>0\), apply \eqref{eq:restr} to
\(\M^\circ\subset N_\rho\). The resulting mass-continuous family
\(\Psi:X\to\Z_k(\M,\partial\M;\mathbb{Z}_2)_0\) satisfies
\[
 (\Psi^*\lambda_{\M,k})^p=(\Phi^*\lambda_{N_\rho,k})^p\ne0,\qquad
 \sup_X\Mass_g(\Psi)\leq(1+\zeta)^k\sup_X\Mass_{g_\rho}(\Phi)+h .
\]
Thus \(\Psi\) is admissible. Taking the infimum over \(\Phi\) using
Lemma~\ref{lem:detect} and letting \(\zeta,h\downarrow0\) gives
\[
 \omega_p^k(\M,g)\leq\omega_p^k(N_\rho,g_\rho).
\]
The closed theorem yields
\[
 \limsup_{p\to\infty}
       p^{-\frac{n-k}{n}}\omega_p^k(\M,g)
 \leq a_{n,k}(\Vol(\M)+\rho)^{\frac{k}{n}}.
\]
Let \(\rho\downarrow0\) and
combine with Proposition~\ref{prop:lower}. This
finishes the proof of
Theorem~\ref{thm:weyl}.

\section*{Acknowledgement}

The AI tool ChatGPT (OpenAI) was used in the preparation of this manuscript.
The authors have reviewed all AI-assisted content and take full responsibility for the final manuscript.

\end{document}